\documentclass[11pt,a4paper]{amsart}

\usepackage[T1]{fontenc}
\usepackage{lmodern}
\usepackage[utf8]{inputenc}
\usepackage[american]{babel}
\usepackage{csquotes}
\usepackage[a4paper,hmargin=2.4cm,vmargin=2cm]{geometry}

\usepackage{tikz}
\usetikzlibrary{arrows.meta} 
\usetikzlibrary{calc}

\usepackage[backend=biber,
            style=numeric-comp,
            sorting=nyt,
            sortcites=true,
            giveninits=true,
            maxbibnames=99,
            isbn=false]{biblatex}
\DeclareFieldFormat{doi}{\url{https://doi.org/#1}}
\AtEveryBibitem{%
  \iffieldundef{doi}{}{%
    \edef\articleDOIURL{\detokenize{https://doi.org/}\thefield{doi}}%
    \iffieldequals{url}{\articleDOIURL}
      {\clearfield{url}}
      {}%
  }%
}

\DeclareNameAlias{author}{family-given}
\DeclareNameAlias{editor}{family-given}

\DeclareDelimFormat[bib,biblist]{multinamedelim}{\addcomma\space}
\DeclareDelimFormat[bib,biblist]{finalnamedelim}{\addcomma\space}
\DeclareDelimFormat[bib,biblist]{nametitledelim}{\addcolon\space}
\DeclareFieldFormat[article,incollection]{title}{#1\isdot}
\DeclareFieldFormat[article]{pages}{#1}
\DeclareFieldFormat{url}{\url{#1}}
\AtEveryBibitem{%
  \clearlist{language}%
  \ifentrytype{book}{\clearfield{pages}\clearfield{pagetotal}}{}}
\renewbibmacro*{in:}{%
  \ifentrytype{article}{}{\printtext{\bibstring{in}\intitlepunct}}}
\renewbibmacro*{volume+number+eid}{%
  \printfield{volume}%
  \setunit{}%
  \printfield[parens]{number}%
  \setunit{\addcomma\space}%
  \printfield{eid}}
\renewbibmacro*{journal+issuetitle}{%
  \usebibmacro{journal}%
  \setunit*{\addspace}%
  \usebibmacro{volume+number+eid}%
  \setunit{\addcomma\space}%
  \printfield{pages}%
  \setunit{\addspace}%
  \usebibmacro{issue+date}%
  \newunit}
\renewbibmacro*{note+pages}{%
  \printfield{note}%
  \ifentrytype{article}{}{%
    \setunit{\bibpagespunct}%
    \printfield{pages}}%
  \newunit}
\renewbibmacro*{publisher+location+date}{%
  \printlist{publisher}%
  \setunit*{\addcomma\space}%
  \printlist{location}%
  \setunit{\addspace}%
  \printtext[parens]{\usebibmacro{date}}%
  \newunit}
\DeclareBibliographyDriver{incollection}{%
  \usebibmacro{bibindex}%
  \usebibmacro{begentry}%
  \usebibmacro{author/translator+others}%
  \setunit{\printdelim{nametitledelim}}\newblock
  \usebibmacro{title}%
  \newunit\newblock
  \usebibmacro{in:}%
  \usebibmacro{byeditor+others}%
  \newunit
  \usebibmacro{maintitle+booktitle}%
  \setunit{\addcomma\space}%
  \printfield{pages}%
  \newunit\newblock
  \usebibmacro{publisher+location+date}%
  \newunit\newblock
  \usebibmacro{doi+eprint+url}%
  \newunit\newblock
  \usebibmacro{addendum+pubstate}%
  \usebibmacro{finentry}}

\usepackage{microtype}

\usepackage{amsmath,amssymb,amsthm,mathtools}
\usepackage{enumitem}

\usepackage{xcolor}
\definecolor{LinkBlue}{HTML}{1F3A5F}
\usepackage[
    colorlinks=true,
    linkcolor=LinkBlue,
    citecolor=LinkBlue,
    urlcolor=LinkBlue,
    hypertexnames=false
]{hyperref}

\usepackage{fancyhdr}
\fancypagestyle{plain}{%
  \fancyhf{}%
}



\theoremstyle{plain}
\newtheorem{theorem}{Theorem}[section]
\newtheorem{lemma}[theorem]{Lemma}
\newtheorem{proposition}[theorem]{Proposition}
\newtheorem{corollary}[theorem]{Corollary}

\theoremstyle{definition}

\newtheoremstyle{remarkstyle}
  {8pt plus 2pt minus 1pt}{8pt plus 2pt minus 1pt}   
  {\normalfont\small}        
  {}                         
  {\itshape}                 
  {.}{.5em}{}

\theoremstyle{remarkstyle}
\newtheorem{remark}[theorem]{Remark}

\theoremstyle{plain}
\newtheorem{theoremA}{Theorem}

\newtheorem{theoremB}{Theorem}

\makeatletter
\def\part{\@startsection{part}{0}%
  \z@{\linespacing\@plus\linespacing}{.5\linespacing}%
  {\normalfont\large\bfseries\centering}}
\def\orig@section{\@startsection{section}{1}%
  \z@{.7\linespacing\@plus\linespacing}{.5\linespacing}%
  {\normalfont\bfseries\centering}}

\def\section{%
  \@ifstar{\uc@sect@star}{\uc@sect@nostar}}

\newcommand{\uc@sect@star}[1]{%
  \orig@section*{\MakeUppercase{#1}}}

\newcommand{\uc@sect@nostar}{%
  \@ifnextchar[{\uc@sect@opt}{\uc@sect@plain}}

\def\uc@sect@opt[#1]#2{%
  \orig@section[#1]{\MakeUppercase{#2}}}

\newcommand{\uc@sect@plain}[1]{%
  \orig@section[#1]{\MakeUppercase{#1}}}
\makeatother

\newcommand{\R}{\mathbb{R}}

\newcommand{\Z}{\mathbb{Z}}

\newcommand{\C}{\mathbb{C}}
\newcommand{\HH}{\mathbb{H}}
\newcommand{\Sph}{\mathbb{S}}

\DeclareMathOperator{\divv}{div}

\newcommand{\T}{\mathbb T}
\newcommand{\dd}{\mathrm{d}}
\newcommand{\ip}[2]{\langle #1,#2\rangle}

\newcommand{\planetheorem}{The complete hyperbolic plane admits a proper
  real analytic isometric embedding into $\R^4$.}
\newcommand{\hyperbolictheorem}{For every integer $n\geq2$ there exists
  a smooth isometric immersion
  \begin{equation*}
    F\colon\HH^n\to\R^{2n}
  \end{equation*}
  such that $\sup_{\HH^n}|\nabla^j\alpha_F|<\infty$ for each integer $j\geq0$.}

\hypersetup{
  pdftitle={A proper real analytic isometric embedding of H2 into R4
    and smooth isometric immersions of Hn into R2n},
  pdfauthor={Felippe Guimar\~aes},
  pdfkeywords={isometric embedding, hyperbolic space, second fundamental form}
}

\title[Isometric immersions of hyperbolic space]
  {A proper real analytic isometric embedding of $\HH^2$ into $\R^4$\\
   and smooth isometric immersions of $\HH^n$ into $\R^{2n}$}
\author[F. Guimar\~aes]{Felippe Guimar\~aes}
\address{Departamento de Matem\'atica,
         Universidade Federal do Rio de Janeiro,
         Av.\ Athos da Silveira Ramos, 149, Bloco C,
         21941-909 Rio de Janeiro, Brazil}
\email{felippe@im.ufrj.br}

\makeatletter
\let\amsart@setauthors\@setauthors
\def\@setauthors{%
  \amsart@setauthors
  \begingroup
  \centering\footnotesize
  \def\address##1##2{##2\par}%
  \def\email##1##2{\href{mailto:##2}{\nolinkurl{##2}}\par}%
  \addresses
  \endgroup
}
\let\@setaddresses\relax
\makeatother


\date{December 27, 2026}

\begin{document}
\begin{abstract}
We construct a proper real analytic isometric embedding of the complete
hyperbolic plane $\mathbb{H}^2$ into Euclidean space $\mathbb{R}^4$.
For every $n\geq2$, we also construct a smooth isometric immersion
of the complete hyperbolic space $\mathbb{H}^n$ into $\mathbb{R}^{2n}$.
\end{abstract}
\maketitle
\thispagestyle{empty}
\raggedbottom
\setlength{\emergencystretch}{2em}

\section{Introduction}\label{sec:introduction}

The hyperbolic plane $\HH^2$ can be realized locally as a surface of
revolution in $\R^3$. By Hilbert's theorem~\cite{Hilbert}, the complete
hyperbolic plane admits no smooth isometric immersion into $\R^3$.
A particularly elegant proof (given as an exercise in Manfredo
do Carmo's book~\cite[Section~\mbox{5-11}, Exercise~3]{doCarmo76})
uses the global Chebyshev net of asymptotic curves that such an
immersion would induce. In 1955 Blanu\v{s}a~\cite{Blanusa55}
constructed a smooth isometric embedding of $\HH^2$ into $\R^6$.
In 1960 Rozendorn~\cite{Rozendorn60} adapted Blanu\v{s}a's method
to construct smooth isometric immersions of
$(\R^2,\dd t^2+f(t)^2\,\dd x^2)$ into $\R^5$ for every smooth
positive function $f$. The immersions obtained by this construction
are neither injective nor real analytic.

In \emph{Spaces and questions}, Gromov~\cite[p.~120]{Gromov00}
asked whether $\HH^2$ admits a smooth isometric immersion into
$\R^4$. In one of a series of recent preprints,
OpenAI~\cite[Theorem~1.1]{OpenAI} proved that every closed smooth
Riemannian surface admits a smooth isometric immersion into $\R^4$.
Applying this result to a closed hyperbolic surface and lifting
the immersion to its universal cover answers Gromov's question.
In his 2017 survey, Gromov~\cite{GromovSurvey} stated the stronger
conjecture that $\HH^n$ admits a proper real analytic isometric
embedding into $\R^{2n}$. Our first result proves this conjecture
for $n=2$.

\begin{theoremA}\label{thm:plane-embedding}
\planetheorem
\end{theoremA}

For $n\geq3$, Cartan~\cite{Cartan20} proved that $2n-1$ is the
least Euclidean dimension in which $\HH^n$ admits local isometric
immersions. Moore~\cite[p.~157 and Theorem~3]{Moore72} conjectured
that no such immersion exists on all of $\HH^n$ and showed that
any such immersion would induce global coordinates with unit
asymptotic coordinate vectors, the higher-dimensional analogue
of a Chebyshev net (see also Dajczer and
Tojeiro~\cite[Chapter~5]{DajczerTojeiro19}).
Henke~\cite{Henke81} constructed smooth isometric immersions of
$\HH^n$ into $\R^{4n-3}$. Henke and
Nettekoven~\cite{HenkeNettekoven87} embedded $\HH^n$ isometrically
in $\R^{6n-6}$ as the graph of a smooth map defined on $\R^n$.
Mirandola and Vit\'orio~\cite[Theorem~1.1]{MirandolaVitorio15}
extended Blanu\v{s}a's method to multiple warped products.
Their paper was the starting point for the present work
(see \hyperref[sec:ai-disclosure]{AI Disclosure}).
Our second result concerns smooth isometric immersions of
hyperbolic spaces in codimension $n$.

\begin{theoremB}\label{thm:hyperbolic-immersion}
\hyperbolictheorem
\end{theoremB}

Here $\alpha_F$ denotes the second fundamental form of $F$, and
we take covariant derivatives with respect to the Levi-Civita
and normal connections. Dajczer, Onti and
Vlachos~\cite{DajczerOntiVlachos21} showed that any isometric
immersion of $\HH^n$ into $\R^{2n-1}$ would have unbounded
second fundamental form. Thus the codimension in
Theorem~\ref{thm:hyperbolic-immersion} is optimal even if we
require only $\alpha_F$ to be bounded.

\subsection*{Main ideas and structure of the paper}

The paper is divided into two largely independent parts that share
key geometric ideas.

In Part~I, our goal is to prove Theorem~\ref{thm:plane-embedding}.
We begin by translating a strictly convex curve $\Gamma$ along a
fixed direction to parametrize a Euclidean plane $E_\Gamma$ in
$\R^4$. We choose $\Gamma$ and the coordinates on $\HH^2$ so that
the resulting embedding $F_0$ is short (an idea going back to
Nash~\cite{Nash54}) and the metric defect $g_{\HH}-G_{F_0}$ is
concentrated in a single direction.
Here $g_{\HH}$ and $g_{\R}$
denote the hyperbolic and Euclidean metrics, respectively, and
$G_F=F^*g_{\R}$ is the metric induced by $F$.

A unit segment of a geodesic in $\HH^2$ corresponds to an arc of
length $\cosh t$ on the parallel at signed distance $t$. To recover these
exponentially growing lengths while keeping the extrinsic displacement
small, we introduce oscillations of progressively higher frequencies,
as in the work of Nash~\cite{Nash54} and Kuiper~\cite{Kuiper}.
We follow the construction of OpenAI~\cite[Section~6]{OpenAI} and
adapt their finite expansion~\cite[Lemma~7.2]{OpenAI} to obtain
a family of smooth proper embeddings whose induced metrics approximate
the hyperbolic metric with the required control of the derivatives
of the metric defect (Section~\ref{sec:profiles}).

Since the transitions between frequencies prevent these embeddings
from being real analytic, we fix a sufficiently accurate approximation
and apply a single Gaussian smoothing to obtain a proper real analytic
embedding whose induced metric remains close to the hyperbolic metric.

To realize the hyperbolic metric exactly, we use Newton's method.
At each step, the idea is to realize the prescribed change in the
metric to first order by a small extrinsic deformation of the surface,
leaving an error quadratic in the first derivatives of the deformation.

Although we know precisely how the metric must change intrinsically,
we still need to find a globally defined variational field along
the embedding that induces this change to first order. It is here
that we use the infinitesimal invertibility of the metric map.
Following the ideas of Gromov~\cite{Gromov72,GromovPDR}, we construct
a differential right inverse for its linearization, which provides
the required field at each step (Section~\ref{sec:inverse}).

This explains our choice of the initial curve $\Gamma$ and the
introduction of a transverse twist in the oscillations. Together,
the bending of $\Gamma$ and the twist ensure that the first normal
space coincides with the entire normal space and give the additional
non-degeneracy conditions needed to construct the differential
right inverse.

We will also need to ensure that the Gaussian smoothing and the
successive corrections preserve the conditions for infinitesimal
invertibility. To show that the maps remain proper embeddings,
we use the orthogonal projection onto
the initial plane $E_\Gamma$ (Section~\ref{sec:projection}).

Finally, following the analytic implicit function method of
Nash~\cite{Nash66} and Gromov~\cite{Gromov72}, we prove that the
series of corrections converges locally uniformly on a common
complex neighborhood of $\R^2$ (Section~\ref{sec:correction}).
By the Weierstrass convergence theorem, the limit of the iterates
is holomorphic and their first derivatives converge locally uniformly
as well. Since the metric error tends to zero, restricting the limit
to the real plane gives the desired proper real analytic isometric
embedding of $\HH^2$ into $\R^4$.

In Part~II, our goal is to prove Theorem~\ref{thm:hyperbolic-immersion}.
The construction is motivated by the obstruction to extending the
surfaces of revolution in $\R^3$ that locally realize the hyperbolic
metric
\begin{equation*}
 \dd t^2+e^{2t}\,\dd x^2.
\end{equation*}
For $a>0$ and $ae^t<1$, we take the radius to be $ae^t$ and the
angular coordinate to be $x/a$. Before the derivative of the radius
reaches one, we triple the angular frequency and divide the radius
by three, preserving the length traced over the original period.
As in Part~I, we use oscillations
of progressively higher frequencies to accommodate the exponential growth of
horizontal lengths.

In higher dimensions we use the multiply warped product structure
of hyperbolic space,
\begin{equation*}
 \HH^n=\R\times_{e^t}\R\times_{e^t}\cdots\times_{e^t}\R.
\end{equation*}
Observe that fixing all but one of the horizontal coordinates gives
a totally geodesic hyperbolic plane. Motivated by the two-dimensional
case, we map the horizontal coordinate lines to circles in mutually
orthogonal planes and change the winding of one circle at a time.
Keeping the other $n-2$ circles in their respective planes leaves
precisely four coordinates in $\R^{2n}$ for the transition. Since
these circles also contribute to the radial coefficient, we subtract
their contribution from the metric to be realized in the remaining
four coordinates. Periodicity in the horizontal variable then reduces
the problem to constructing an isometric immersion of an annulus
into $\R^4$ (Section~\ref{sec:hyperbolic-space}).

There are two difficulties. First, the immersion
of the annulus must change the winding and agree with the prescribed
immersions near both boundary circles. Second, we must fit the
resulting strips together to obtain a smooth isometric immersion
of the whole hyperbolic space.

To address the first difficulty, we observe that a change of
coordinates and a homothety bring the prescribed metric arbitrarily
close in $C^\infty$ to the flat product metric on a fixed annulus.
We therefore first seek an isometric immersion of a flat annulus
into $\R^4$ joining a circle
traversed once to a circle of one third the radius traversed three
times in the opposite direction.
This choice of winding allows us to connect the two circles by an explicit
family of closed curves of the same length with nowhere vanishing
curvature (Section~\ref{sec:flat-ribbons}).

As in Part~I, we will need the infinitesimal invertibility of the
metric map to realize prescribed changes in the metric through
extrinsic deformations of the surface. Here we construct a right
inverse for the linearization by integrating along each parallel,
using a reflection symmetry to obtain a periodic solution
(Section~\ref{sec:relative-metric}).

Along each curve of the family we construct a flat ribbon in $\R^3$
and bend its radial lines into the fourth dimension. Like the
transverse twist in Part~I, this bending ensures that the first
normal space coincides with the entire normal space and provides
the additional non-degeneracy needed to construct the right inverse.

We apply the Nash-Moser theorem in the form given by
Hamilton~\cite[Part~III]{Hamilton82}, working with immersions
that preserve the reflection symmetry and with corrections that
vanish to all orders at the boundary. We use the theorem first
to join nearby ribbons to form the flat annulus and then, after
adjusting the two ends, to realize the rescaled metric exactly
(Section~\ref{sec:warped-annulus}).

Finally, we undo the rescaling. To fit the strips together, we
choose the initial radii and the width of the strip so that after
the change of winding we recover the same radii up to a cyclic
permutation. This allows us to repeat the strip by isometries and
obtain a smooth isometric immersion of all of $\HH^n$. Periodicity
in the horizontal directions reduces the estimates on one strip
to a compact set, and the isometries carry the bounds on the second
fundamental form and all its covariant derivatives to every strip.

\part*{Part I. A proper real analytic embedding of the hyperbolic plane}
\section{Preliminaries}\label{sec:preliminaries}

We will construct a proper embedding and then deform it slightly
to prescribe its metric. To see which properties the embedding
must have, we first consider the effect of an infinitesimal
deformation on the three coefficients of the metric.

Let $F\colon M^2\to\R^4$ be an immersion. Given a metric $g$ on $M$,
we call $F$ \emph{short} if $g-G_F$ is positive semidefinite.
Write $\alpha_F$ for the second fundamental form and $\nabla$ for the Levi-Civita
connection of $G_F$. In local coordinates (using both $\ip{\cdot}{\cdot}$
and the dot for $g_{\R}$) put $F_i=\dd F(\partial_i)$,
$F_{ij}=\partial_i\partial_j F$ and
\begin{equation*}
 m_{ij}=G_F(\partial_i,\partial_j)=\ip{F_i}{F_j},\qquad
 (m^{ij})=(m_{ij})^{-1},\qquad
 \alpha_{ij}=\alpha_F(\partial_i,\partial_j)=(F_{ij})^\perp .
\end{equation*}
The differential of the metric map $\mathcal G(F)=G_F$ in the
direction of a field $V$ along $F$ is
\begin{equation}\label{eq:first-variation}
 (D\mathcal G_F[V])_{ij}=F_i\cdot\partial_j V+F_j\cdot\partial_i V.
\end{equation}
Consequently, a solution of $D\mathcal G_F[V]=g-G_F$ leaves
only the quadratic error
\begin{equation*}
 (g-G_{F+V})_{ij}=-\partial_i V\cdot\partial_j V.
\end{equation*}
If we can control the first derivatives of $V$, we can repeat
this procedure with a smaller error.

Write $V=\dd F(Z)+\nu$, where $Z$ is tangent to $M$ and $\nu$ is normal
to $F$. The one-form $\omega(X)=\ip{V}{\dd F(X)}=G_F(Z,X)$ determines
the tangential component of $V$. Since the $F_i$ need not be
orthonormal, we use the inverse of their Gram matrix,
\begin{equation*}
 \omega_i=\ip{V}{F_i}=\sum_{j=1}^2m_{ij}Z^j,\qquad
 Z=\sum_{i,j=1}^2m^{ij}\omega_j\partial_i,\qquad
 V^\top=\sum_{i,j=1}^2m^{ij}\omega_j F_i .
\end{equation*}
Differentiating $\omega_i$ and using the Gauss formula
in~\eqref{eq:first-variation} gives
\begin{equation}\label{eq:normal-metric-variation}
 (D\mathcal G_F[V])_{ij}=\nabla_i\omega_j+\nabla_j\omega_i
                         -2\ip{\alpha_{ij}}{\nu}.
\end{equation}

Let $N_FM(p)$ denote the normal space of $F$ at $p\in M$.
The contribution of a normal variation at $p$ is given by
\begin{equation*}
 \mathcal B_p\colon N_FM(p)\to\operatorname{Sym}^2(T_p^*M),\qquad
 \mathcal B_p(\nu)(X,Y)=-2\ip{\alpha_F(X,Y)}{\nu}.
\end{equation*}
The rank of $\mathcal B_p$ is precisely the dimension of the first
normal space
\begin{equation*}
 N_1^F(p)=\operatorname{span}\{\alpha_{11},\alpha_{12},\alpha_{22}\}.
\end{equation*}
Since this dimension is at most two, a normal variation can prescribe
at most two of the three metric coefficients independently.
When $N_1^F(p)=N_FM(p)$, there is a unique nonzero symmetric
contravariant tensor $Q$ at $p$, up to a scalar factor, such that
\begin{equation*}
 Q^{11}\alpha_{11}+2Q^{12}\alpha_{12}+Q^{22}\alpha_{22}=0 .
\end{equation*}
Contracting~\eqref{eq:normal-metric-variation} with $Q$ eliminates
$\nu$. Thus, for a prescribed symmetric tensor $h$, the equation
$D\mathcal G_F[V]=h$ requires
\begin{equation}\label{eq:tangential-compatibility}
 Q^{ij}\nabla_i\omega_j=\tfrac12 Q^{ij}h_{ij},
\end{equation}
where we sum over repeated indices. Conversely, once $\omega$ solves
this scalar differential equation, the tensor with coefficients
$h_{ij}-\nabla_i\omega_j-\nabla_j\omega_i$ lies in the kernel of
contraction with $Q$. This kernel contains the image of $\mathcal B_p$
and both have dimension two. Hence the remaining two independent
equations determine $\nu$ pointwise.

For the surfaces constructed in Section~\ref{sec:profiles}, we will solve
\eqref{eq:tangential-compatibility} by differentiating the data
(Section~\ref{sec:inverse}). We also use the Gauss equation
\begin{equation}\label{eq:pre-gauss}
 K(G_F)\det(m_{ij})=\alpha_{11}\cdot\alpha_{22}-|\alpha_{12}|^2.
\end{equation}

\section{A short plane and its metric approximations}\label{sec:profiles}

In Fermi coordinates $(t,s)$ about a geodesic of $\HH^2$ we have
$g_{\HH}=\dd t^2+a^2\,\dd s^2$, where $a(t)=\cosh t$. A unit segment
of the central geodesic corresponds to an arc on the parallel at signed
distance $t$, and the arc length $a(t)$ grows exponentially toward
both ends.

Let $e_1,\ldots,e_4$ be the standard basis of $\R^4$. We will
construct the curve $\Gamma$ in the plane
$E_\Gamma=\operatorname{span}\{e_1,e_2\}$. Write
$\R^4=E_\Gamma\oplus E_\Gamma^\perp$ and fix $0<c<1$.
For $s=x$ the plane $\bar F_0(t,x)=cx e_1+t e_2$ has defect
\begin{equation*}
 g_{\HH}-G_{\bar F_0}=(a^2-c^2)\,\dd x^2 .
\end{equation*}
Thus we need only correct the $xx$ coefficient, which we do by
bending the rulings $t=\mathrm{constant}$ out of $E_\Gamma$ to lengthen them.
If we leave the transverse lines straight, their acceleration gives
no normal direction. We first bend them within $E_\Gamma$ while preserving
the same rank-one defect.

We parametrize the plane $E_\Gamma$ by translating a curve
$\Gamma\colon\R\to E_\Gamma$ along $e_1$. Put
\begin{equation*}
 F_0(t,x)=\Gamma(t)+cx e_1,\qquad Y=\Gamma',\qquad p=Y\cdot e_1 .
\end{equation*}
The shear $s=x+\beta(t)$, with $\beta(0)=0$, allows us to match the
mixed coefficient by taking $a^2\beta'=cp$. Matching the $tt$
coefficient then requires
\begin{equation*}
 |Y|^2=1+a^2(\beta')^2=1+c^2p^2/a^2 .
\end{equation*}
Since we are free to prescribe the direction of $Y$, we choose the
slope $\rho=\tanh(t/2)$ so that $\rho'=1/(1+a)$. The speed condition gives
\begin{equation*}
 Y=q(\rho e_1+e_2),\qquad
 q=\bigl(1+(1-c^2/a^2)\rho^2\bigr)^{-1/2},\qquad
 \Gamma(t)=\int_0^t Y(u)\,\dd u .
\end{equation*}
Thus
\begin{equation}\label{os-target}
 g_{\HH}=\dd t^2+a^2\bigl(\dd x+cp\,a^{-2}\,\dd t\bigr)^2,\qquad
 g_{\HH}-G_{F_0}=(a^2-c^2)\,\dd x^2 .
\end{equation}
Since $\Gamma_2'=q\ge1/\sqrt2$, the second coordinate recovers $t$
and the first then recovers $x$. Both $F_0\colon\R^2\to E_\Gamma$ and its
inverse are Lipschitz for the Euclidean metrics.

Writing $\Gamma_1=u(\Gamma_2)$, we have $u'(\Gamma_2)=\rho$ and
$u''(\Gamma_2)=\rho'/q>0$, so $\Gamma$ is a strictly convex graph.
For $C=Y'$, its curvature satisfies
\begin{equation}\label{os-frame}
 |\det_{E_\Gamma}(Y,aC)|=a|\det_{E_\Gamma}(\Gamma',\Gamma'')|
 =a|\Gamma'|^3|\kappa_\Gamma|=q^2\frac{a}{1+a}\ge\tfrac14 .
\end{equation}
For positive functions $f,h$ we write $f\asymp h$ if
$c_1h\le f\le c_2h$ for constants $c_1,c_2>0$ independent of the
variables under consideration. Since $|\Gamma'|$ is bounded above
and away from zero, \eqref{os-frame} gives $|\kappa_\Gamma|\asymp a^{-1}$.

The acceleration $\Gamma''$ is tangent to the initial plane $E_\Gamma$ but
acquires a normal component once the rulings leave $E_\Gamma$. In
Section~\ref{sec:inverse} we will combine this bending with a transverse
rotation of the oscillations so that $\alpha_{tt}$ and $\alpha_{tx}$
span the normal plane.

The vectors $Y,aC$ have bounded derivatives of every order, as
follows from the formulas for $\rho'$ and $q$. Thus by~\eqref{os-frame}
the loss in recovering a vector in $E_\Gamma$ from its inner products with
$Y,C$ is at most a factor $a$, also after differentiation.

\subsection{Angular velocities and doubling of the frequency}

We now lengthen the rulings of $F_0$. Since $\alpha_{F_0}=0$,
a normal variation preserves the metric to first order. Even the
$xx$ equation for a general variation $w$ would require
$2c\,\partial_x(w\cdot e_1)=a^2-c^2$, which admits no bounded
solution along a ruling.

Following Nash~\cite{Nash54} and Kuiper~\cite{Kuiper}, we add length
by oscillating at high frequency while keeping the points close to
their original positions. For a periodic profile
$U\colon\R\times\T\to\R^4$, where $\T=\R/(2\pi\Z)$, we regard
$t$ and $\theta$ as independent variables.
Writing $U_\theta=\partial_\theta U$, we have on a strip of constant
frequency $k>0$
\begin{equation*}
 \partial_x\bigl(k^{-1}U(t,kx)\bigr)=U_\theta(t,kx).
\end{equation*}
Thus we may prescribe the change in velocity first and then recover
the displacement by integration.

As in OpenAI~\cite[Section~6]{OpenAI}, we take the oscillatory part
of the velocity perpendicular to the velocity and acceleration of
the transverse curve. By~\eqref{os-frame} this leaves the fixed plane
$E_\Gamma^\perp$. We seek a velocity $X$ of length $a$ and mean $ce_1$, i.e.,
\begin{equation*}
 X=ce_1+V,\qquad V\in E_\Gamma^\perp,\qquad |V|=R=(a^2-c^2)^{1/2},\qquad
 \langle V\rangle(t)=\frac1{2\pi}\int_0^{2\pi}V(t,\theta)\,\dd\theta=0 .
\end{equation*}
For a periodic function $f$ with $\langle f\rangle=0$, let $If$
denote its unique periodic primitive in $\theta$ with zero mean.
The first profile $U_1=I(V)$ takes values in $E_\Gamma^\perp$ and
satisfies $U_{1,\theta}=V$, so the ruling of
$F_*=F_0+k^{-1}U_1(t,kx)$ has velocity $X(t,kx)$. Over one period
its length is $2\pi a/k$ and its endpoints are $2\pi c/k$ apart.

Since $|V|=R\leq a$, we have $|F_*-F_0|=O(a/k)$.
We therefore increase the frequency $k$ as $|t|$ grows to keep both
the displacement and the errors in the other metric coefficients
small. A smooth phase $k(t)x$ would
introduce the factor $k'(t)x$ upon differentiation in $t$, unbounded
along any ruling where $k'(t)\ne0$. We keep $k$ constant on each
strip and deform the velocity loop into its double traversal before
passing to the next strip.

A homotopy preserves the winding number of $V/R$ in the unit circle
of $E_\Gamma^\perp$, whereas a double traversal doubles it. The winding number
must therefore vanish. We let the direction of $V$ move back and
forth along an arc, adjusting the angular range to keep the mean zero.

In the coordinate basis $e_3,e_4$ of $E_\Gamma^\perp$ write
$\mathbf e(\phi)=\cos\phi\,e_3+\sin\phi\,e_4$. For the deformation parameter
$s\in[0,1]$ we seek unit vectors $v_s=\mathbf e(\psi_s)$ with
$\langle v_s\rangle=0$ and $v_1(\theta)=v_0(2\theta)$. Put
\begin{equation*}
 f_s(\theta)=(1-s)\sin\theta+s\sin(2\theta),\qquad
 \psi_s(\theta)=2\arctan(\lambda_s f_s(\theta)),
\end{equation*}
where $\lambda_s>0$ is to be chosen. Since $\psi_s$ is odd,
$\langle\sin\psi_s\rangle=0$, so we only need to balance the first
component by requiring
\begin{equation*}
 \langle\cos\psi_s\rangle
 =\left\langle\frac{1-\lambda_s^2 f_s^2}{1+\lambda_s^2 f_s^2}
            \right\rangle=0 .
\end{equation*}
As $\lambda$ increases from zero to infinity the mean decreases
from $1$ to $-1$, since $f_s$ has only finitely many zeros. Its
derivative is negative for $\lambda>0$, so $\lambda_s$ is unique
and depends smoothly on $s$. Since doubling the argument preserves the mean,
$\lambda_1=\lambda_0$ and
\begin{equation}\label{os-angular-doubling}
 \psi_1(\theta)=\psi_0(2\theta).
\end{equation}

Take $h_0=(\log 2)/8$ and choose a smooth function
$\chi\colon[0,1]\to[0,1]$ equal to zero on $[0,1/4]$ and one on
$[3/4,1]$. We divide the plane into strips and take
$d=1$, $s=0$ on the central strip $|t|\le h_0$. On either end, when
$(j+1)h_0\le |t|\le(j+2)h_0$, $j=0,1,\ldots$, put
\begin{equation*}
 d=2^j,\qquad s=\chi\bigl(|t|/h_0-j-1\bigr).
\end{equation*}
For an integer $N\ge1$ set $k=Nd$, $z=1/k$ on each strip and evaluate
its profiles at $\theta=kx$. The two strips adjacent to the central
one start with the same angular data. At each subsequent join,
$\psi_1(kx)=\psi_0(2kx)$ by~\eqref{os-angular-doubling}. Since $\chi$
is constant near the endpoints, the two expressions agree on collars
of the join. Our choice of $h_0$ gives $2^{|t|/h_0}=e^{8|t|}$, so
$d\asymp a^8$ on the whole plane.

We differentiate profiles in $(t,\theta)$ with $k$ fixed. All
estimates on profiles below hold after any fixed number of such
differentiations, with constants allowed to depend on that number. We use
coordinate derivatives and component norms. A subscript $L$ allows
dependence on the number of terms in the finite expansion.

Rotating the loop in $E_\Gamma^\perp$ preserves both the speed and the mean of
the rulings. We use this freedom to make the direction of $V$ vary
transversely even where it reverses its motion on the circle.
For a constant $\Omega>0$ put
\begin{equation}\label{os-twist}
 \phi(t,\theta)=\Omega t+\psi_{s(t)}(\theta),\qquad
 V(t,\theta)=R(t)\mathbf e(\phi(t,\theta)).
\end{equation}
Since $\phi_t=\Omega+s'\partial_s\psi_s$ and
$|\det_{E_\Gamma^\perp}(V,V_t)|=R^2|\phi_t|$, a sufficiently large $\Omega$ makes
$V,V_t$ span $E_\Gamma^\perp$ even at points where $\partial_\theta\phi=0$.
Together with $Y,C$ in $E_\Gamma$ this gives the frame used in
Section~\ref{sec:inverse}.

We will need to adjust a field in $E_\Gamma^\perp$ to have mean zero while
preserving its component along $V$. Let
$Q_\theta=\operatorname{proj}_{V^\perp\cap E_\Gamma^\perp}$
on $E_\Gamma^\perp$.
The kernel of $\langle Q_\theta\rangle$ is the intersection of
the lines spanned by $V$ on a parallel. It is trivial since
$\psi_s$ is nonconstant. The inverse is uniformly bounded by
compactness of $[0,1]$ and invariance under rotation. All derivatives
of $V/R$ in $(t,\theta)$ are bounded for fixed $\Omega$, and $R\asymp a$.

\subsection{The finite expansion}

Prescribing the speed on each parallel leaves open how far apart
neighboring parallels are and at what angle the transverse curves
meet them. Recall that $F_*=F_0+zU_1(t,kx)$ on each strip.
Since $U_1$ is perpendicular to both $Y$ and $Y'$, we have
$Y\cdot U_{1,t}=0$. Consequently, in the coordinates $(t,x)$,
\begin{equation*}
 G_{F_*}-g_{\HH}=
 \begin{pmatrix}
 z^2|U_{1,t}|^2 & zX\cdot U_{1,t}\\
 zX\cdot U_{1,t} & 0
 \end{pmatrix}.
\end{equation*}
For a second periodic profile $U_2(t,\theta)$, adding $z^2U_2(t,kx)$
changes the $x$-derivative by $zU_{2,\theta}$. Its contribution to the mixed coefficient at
order $z$ is $Y\cdot U_{2,\theta}$, which
has zero mean since $Y$ is independent of $\theta$. We use it to
cancel the oscillating part of $X\cdot U_{1,t}$ and adjust the
velocity of $\Gamma$ to cancel the mean.

Each further profile allows us to cancel one more power of $z$.
Since each differentiation in $x$ costs a factor $k$, increasing
$k$ alone need not make the derivatives of the error small. We
will first choose the number $L$ of profiles according to the accuracy
required in Section~\ref{sec:correction} and then take $N$ large.
We adapt the expansion of~\cite[Lemma~7.2]{OpenAI}, matching the
profiles across frequency changes. For earlier finite-order
approximations in $\R^3$, see
Poznyak~\cite[\S2.3, Theorem~5]{Poznyak}.

\begin{proposition}\label{prop:approx}
For each $L\ge2$ and each $N\ge1$ there is a smooth map $F=F_{L,N}\colon\R^2\to\R^4$
given on each strip by
\begin{equation}\label{os-ansatz}
 F=\Gamma_N(t)+cx e_1+\sum_{i=1}^L z^iU_i(t,kx),\qquad
 \Gamma_N'=Y+\sum_{i=1}^L z^i m_i,\qquad \Gamma_N(0)=\Gamma(0).
\end{equation}
Here $m_i(t)\in E_\Gamma$ and $U_i(t,\theta)\in\R^4$ with
$\langle U_i\rangle=0$. With all derivatives in $(t,\theta)$ up to
any fixed order, we have
\begin{equation}\label{os-profbounds}
 U_i=O_L(a^{3i-2}),\qquad m_i=O_L(a^{3i-1}),\qquad U_1=I(V).
\end{equation}
For $j,h\ge0$, each coefficient of the metric error in the
coordinates $(t,x)$ satisfies
\begin{equation}\label{os-defect}
 \big|\partial_t^j\partial_x^h(G_F-g_{\HH})\big|
 \le C_{L,j,h} N^{h-L}a^{8h+2-5L}.
\end{equation}
With $W=N(2+a)^8$, all derivatives of $F$ of order $r\ge1$ are bounded by
$C_{L,r} W^r$. In addition,
\begin{equation}\label{os-slow}
 |\Gamma_N-\Gamma|\le C_L N^{-1},\qquad
 |\partial_t^j(\Gamma_N'-Y)|\le C_{L,j}N^{-1}a^{-6}\quad(j\ge0).
\end{equation}
\end{proposition}

\begin{proof}
The leading velocities $Y$ and $X=ce_1+V$ induce $g_{\HH}$, since
$|X|=a$ and $Y\cdot X=cp$. We will construct the corrections recursively
on each strip, bound their growth, and show that they agree near each join.

Write $Y_0=Y$, $X_0=X$, and use the notation
\begin{equation*}
 Y_i=m_i+U_{i,t}\ (1\le i\le L),\qquad
 X_j=U_{j+1,\theta}\ (1\le j<L),\qquad \Pi f=f-\langle f\rangle.
\end{equation*}
Then $F_t=\sum_{i=0}^{L}z^iY_i$ and $F_x=\sum_{j=0}^{L-1}z^jX_j$.
The indices differ because $\partial_x(z^{i+1}U_{i+1}(t,kx))
=z^i U_{i+1,\theta}(t,kx)$, whereas $\partial_t$ preserves the
power of $z$.

Suppose $U_i$ and all earlier data are known. We use the correction
$m_i\in E_\Gamma$ to $\Gamma_N'$ in degree $i$ to cancel the mean errors
in the $tt$ and $tx$ coefficients. This gives
\begin{align}
 2Y\cdot m_i&=-\left\langle\sum_{h=1}^{i-1}Y_h\cdot Y_{i-h}\right\rangle,
  \label{os-mean1}\\
 ce_1\cdot m_i&=-\left\langle X\cdot U_{i,t}
    +\sum_{h=1}^{i-1}Y_h\cdot X_{i-h}\right\rangle.
  \label{os-mean2}
\end{align}
Here we used $\langle X\rangle=ce_1$ and $\langle X_j\rangle=0$
for $j\ge1$ (empty sums are zero). The system
has a uniformly bounded inverse with all derivatives, since
$Y\cdot e_2=q\ge 1/\sqrt2$ and $c$ is fixed and positive.

For $i<L$ put $\ell=i+1$ and define the known functions
\begin{align*}
 h&=-X\cdot Y_i-\sum_{j=1}^{i-1}Y_j\cdot X_{i-j},\\
 k_0&=-\tfrac12\Pi\sum_{j=1}^{\ell-1}Y_j\cdot Y_{\ell-j},\qquad
 e=-\tfrac12\sum_{j=1}^{i-1}X_j\cdot X_{i-j}.
\end{align*}
The degree-$i$ mixed and $xx$ equations
and the nonconstant part of the degree-$\ell$ $tt$ equation follow from
\begin{equation}\label{os-pairings}
 Y\cdot U_{\ell,\theta}=h,\qquad
 Y\cdot U_{\ell,t}=k_0,\qquad X\cdot U_{\ell,\theta}=e.
\end{equation}
The first two equations determine the $E_\Gamma$-component $T$ of $U_\ell$.
Since $\langle h\rangle=0$ by~\eqref{os-mean2}, we can integrate the
first in $\theta$ and differentiate the result in $t$ to obtain
\begin{equation*}
 Y\cdot T=Ih,\qquad C\cdot T=(Ih)_t-k_0.
\end{equation*}
By~\eqref{os-frame} this system determines $T$ pointwise, with
$\langle T\rangle=0$, $Y\cdot T_\theta=h$ and $Y\cdot T_t=k_0$.

For the last equation we need a field $J$ in $E_\Gamma^\perp$ of mean zero with
$V\cdot J=r$, where $r=e-ce_1\cdot T_\theta$. Subtracting the mean
of $rV/R^2$ could change its component along $V$. We therefore
subtract a field perpendicular to $V$ with that same mean. Put
\begin{equation}\label{os-primitive}
 J=\frac{rV}{R^2}-Q_\theta\langle Q_\theta\rangle^{-1}
   \left\langle\frac{rV}{R^2}\right\rangle,\qquad U_\ell=T+IJ .
\end{equation}
Since $E_\Gamma^\perp$ is fixed, $(IJ)_t$ also lies in $E_\Gamma^\perp$. This proves
\eqref{os-pairings}.
The initial nonconstant degree-one $tt$ equation holds by $Y\cdot U_{1,t}=0$. The
induction therefore cancels every coefficient in degrees $1,\ldots,L-1$ and also the
$tt$ coefficient in degree $L$, after the final choice of $m_L$.

We keep track of the growth of the terms in the induction as
$t\to\pm\infty$ to estimate the metric error and its derivatives in
the coordinates $(t,x)$. Assuming~\eqref{os-profbounds} at the
previous stages gives $Y_h=O_L(a^{3h-1})$ for the known positive
indices and $X_j=O_L(a^{3j+1})$ for the known indices $j\ge0$
(with $Y_0=Y=O(1)$). In~\eqref{os-mean2} the apparent contribution $\langle m_h\cdot
X_{i-h}\rangle$ is zero, so both right sides of~\eqref{os-mean1} and~\eqref{os-mean2}
are $O_L(a^{3i-1})$. Thus $m_i$ has the required bound.
In $k_0$ the projection $\Pi$ removes every product
$m_j\cdot m_{\ell-j}$. Each remaining product contains at least
one derivative of an oscillating profile. Hence
\begin{equation*}
 h,k_0=O_L(a^{3\ell-3}),\qquad T=O_L(a^{3\ell-2}),\qquad
 e,r=O_L(a^{3\ell-1}).
\end{equation*}
Indeed, the power of $a$ gained by removing the mean compensates
for the factor $a$ in solving for $T$ by~\eqref{os-frame}.
Both terms of $J$ in~\eqref{os-primitive} gain a factor $R^{-1}$.
This proves the bound on $U_\ell$, starting from $U_1=O(a)$.
The same estimates hold after any fixed number of differentiations in
$(t,\theta)$ since the normalized frames and their inverses have bounded derivatives,
and averaging and taking periodic primitives preserve these bounds.

We verify that the corrections agree on the collars. In the variable
$x$ the leading velocities agree by~\eqref{os-angular-doubling}.
The mean and the primitive of mean zero of a periodic function
(the latter for zero mean) are unchanged if we use twice its period.
Indeed, the primitive for the shorter period also satisfies the
normalization for the longer one. Now absorb the factors $z^i$
into $U_i,m_i,Y_i,X_i$ at index $i$. The recursion is then the same
in the variable $x$, with $\partial_\theta$ replaced by $\partial_x$
and $I$ by the primitive in $x$. In fact,
$\partial_x(z^{i+1}U_{i+1})=z^iX_i$ and
$I_x[f(k\,\cdot)](x)=z(If)(kx)$ for zero mean $f$. Thus the evaluated corrections
agree at every step. Integrating the resulting global velocity
with the initial condition in~\eqref{os-ansatz} gives $\Gamma_N$.

Since the velocity polynomials have degrees $L$ and $L-1$,
respectively, the cancellation just proved gives the exact remainder
\begin{equation*}
 G_F-g_{\HH}=\sum_{r=L}^{2L} k^{-r} E_r(t,kx),
 \qquad E_r=O_L(a^{3r+2})
\end{equation*}
where the bound on $E_r$ holds with all derivatives in $(t,\theta)$
up to any fixed order by the product bounds on $Y_i,X_j$.
After $h$ differentiations in $x$, each term is
$O_L(k^{h-r}a^{3r+2})=O_L(N^{h-r}a^{8h+2-5r})$.
Derivatives in $t$ preserve this bound, also on the collars.
Summation gives~\eqref{os-defect}.

To estimate the derivatives of $F$ of order $r\ge1$, recall that
$z^iU_i$ is bounded by $C_L N^{-i}a^{-5i-2}$ together with its
derivatives in $(t,\theta)$ up to any fixed order. On each strip,
$k$ is constant and differentiation in $x$ amounts to applying
$k\partial_\theta$ to the profile. Since $k\le CW$, differentiating
$r$ times in $(t,x)$ introduces a factor of at most $C_r W^r$.
Finally, $z^im_i=O_L(N^{-i}a^{-5i-1})$ with all derivatives in $t$
up to any fixed order on each strip, and $a^{-6}$ is integrable
on $\R$. This proves~\eqref{os-slow} and the asserted bounds for
the derivatives of $F$ of order $r\ge1$.
\end{proof}

\section{Preserving properness and injectivity}\label{sec:projection}

The points of $F_{L,N}$ are uniformly close to those of $F_0$.
This alone does not exclude self-intersections, since the leading
oscillation has an $x$-derivative of length $(a^2-c^2)^{1/2}$.
We therefore use the orthogonal projection $\pi_{E_\Gamma}$ onto $E_\Gamma$.
Since $\pi_{E_\Gamma}\circ F_*=F_0$, only the change in the generating curve
and the higher profiles contribute to $D(\pi_{E_\Gamma}\circ F_{L,N}-F_0)$.
This allows us to recover both parameters even after a small change
in the first derivatives.

\begin{proposition}\label{prop:projection}
There exists $\epsilon_0>0$ such that for each fixed $L\ge2$ and all
sufficiently large $N$, the map $F_{L,N}+H_0$ is a proper embedding
for every $C^1$ map $H_0\colon\R^2\to\R^4$ satisfying
\begin{equation}\label{os-tolerance}
 \sup_{\R^2}|DH_0|\le\epsilon_0 .
\end{equation}
Its image is a graph over $E_\Gamma$.
\end{proposition}

\begin{proof}
Since $\pi_{E_\Gamma} U_1=0$,
\eqref{os-ansatz}, \eqref{os-profbounds} and \eqref{os-slow} give
\begin{equation*}
 \sup_{\R^2}|D(\pi_{E_\Gamma}\circ F_{L,N}-F_0)|\le C_L/N .
\end{equation*}
Indeed, for $i\ge2$ differentiation in $x$ of the $i$th term
gives $O_L(k^{1-i}a^{3i-2})=O_L(N^{-1}a^{-4})$, and the
$t$-derivative is smaller. As $F_0^{-1}$ is Lipschitz, for small
$\epsilon_0$ and large $N$ the map
$\pi_{E_\Gamma}\circ(F_{L,N}+H_0)\circ F_0^{-1}$ on $E_\Gamma$ is
the identity plus a map of Lipschitz constant less than $1/2$.
It is a global
$C^1$ diffeomorphism by the contraction mapping theorem and the
inverse function theorem.
\end{proof}

\section{A differential inverse for the metric variation}\label{sec:inverse}

We have obtained proper smooth graphs whose metrics are as close
to $g_{\HH}$ as we wish in any prescribed finite number of derivatives.
To remove the error, which may now have either sign, we return
to the linear equation of Section~\ref{sec:preliminaries}.

On the initial plane the acceleration of $\Gamma$ was tangential.
Once the rulings leave the plane it acquires a normal component.
We choose the twist so that this bending and the rotation of
the velocity from one parallel to the next give two independent
normal vectors $\alpha_{tt}$ and $\alpha_{tx}$.
A normal variation can then prescribe the first variations of the
$tt$ and $tx$ coefficients of the metric. Since this also determines
its effect on the $xx$ coefficient, we use the tangential part of
the variation to solve the remaining equation
\eqref{eq:tangential-compatibility}.

The five vectors $F_t,F_x,F_{tt},F_{tx},F_{xx}$ cannot be independent
in $\R^4$. Thus Nash's algebraic solution for free maps~\cite{Nash56}
does not apply. Following Gromov's approach to infinitesimal
inversion~\cite{Gromov72,GromovPDR}, we seek a right inverse that
differentiates the prescribed metric variation. Its order must be
bounded independently of $L$ so that we can choose the finite
expansion to compensate for this loss of derivatives.

\begin{proposition}\label{prop:inverse}
One can choose the twist speed in~\eqref{os-twist} so that there
are integers $q,j_0$ and a linear differential operator $R_f$ of
order at most $q$ taking symmetric two-tensors $h$ to fields along
$f\colon\R^2\to\R^4$. Its coefficients are rational functions of
the derivatives of $f$ of orders $1$ through $j_0$ in $(t,x)$.
Wherever the denominators are nonzero,
\begin{equation*}
 D\mathcal G_f[R_f h]=h .
\end{equation*}
At the maps $F=F_{L,N}$ of Proposition~\ref{prop:approx}, each
denominator, written as a polynomial in the jets, has absolute value at
least $c_L W^{-E_0}$, where $W=N(2+\cosh t)^8$. The orders and the
exponent $E_0$ are independent of $L\ge4$. For each such $L$ the
bounds hold for all sufficiently large $N$.
\end{proposition}

Before proving Proposition~\ref{prop:inverse}, we will need to construct
a differential right inverse for the metric variation under three
non-degeneracy conditions. We will then derive the estimates needed
to verify these conditions for the approximations $F_{L,N}$.

D'Ambra and Loi~\cite{DAmbraLoi} proved infinitesimal invertibility
on an open set of maps from $\R^2$ to $\R^4$. To obtain explicit
bounds for our family, we reduce the problem to a scalar compatibility
equation as in De Leo~\cite{DeLeo10,DeLeo19} and solve it by commutators.

We express the two unknowns in the scalar equation in terms of a
single function and its first derivatives so that only a multiple
of the function remains. Where the coefficient is nonzero, we
recover the function by division.

For an immersion $F$ in coordinates $(t,x)$ put
$\Delta=\det[F_t,F_x,F_{tt},F_{tx}]$. By the Gauss formula,
\begin{equation*}
 |\Delta|=|\det[F_t,F_x,\alpha_{tt},\alpha_{tx}]|
 =\sqrt{\det(m_{ij})}\,|\alpha_{tt}\wedge\alpha_{tx}|.
\end{equation*}
Thus $\Delta\ne0$ precisely when $\alpha_{tt},\alpha_{tx}$ span
the normal plane. We may then express $\alpha_{xx}$ in this basis
and normalize the tensor $Q$ of~\eqref{eq:tangential-compatibility}
by $Q^{xx}=1$. The equation
\begin{equation}\label{iv-global-frame}
 \gamma^t F_t+\gamma^x F_x+Q^{tt}F_{tt}+2Q^{tx}F_{tx}=-F_{xx}
\end{equation}
determines the pair $\gamma=(\gamma^t,\gamma^x)$ and the remaining
entries of $Q$ by Cramer's rule. Its normal part is $Q^{ij}\alpha_{ij}=0$.
Its tangential part gives $\gamma^j=-Q^{i\ell}\Gamma^j_{i\ell}$,
where $\Gamma^j_{i\ell}$ are the Christoffel symbols of $G_F$.

Put $d=\det Q$, $f=\gamma-\divv Q$, where $(\divv Q)^j=\partial_iQ^{ij}$,
and $Z=\operatorname{adj}(Q)f$. Define
\begin{equation}\label{iv-curl}
 T=d(\partial_tZ_x-\partial_xZ_t)-(\partial_t d)Z_x+(\partial_x d)Z_t .
\end{equation}
For $d\ne0$ the one-form $\eta=Z/d$ satisfies
\begin{equation}\label{iv-cleared}
 T=d^2(\partial_t\eta_x-\partial_x\eta_t).
\end{equation}
We use the expression for $T$ in~\eqref{iv-curl} to avoid dividing
by $d$ when the limiting matrix in angular coordinates is singular.
For a fixed integer $J\ge0$ put
$S=\sum_{j=0}^J(\partial_x^jT)^2$. We now invert~\eqref{eq:first-variation}
wherever $\Delta d S\ne0$.

For a variation $w$ write $\omega_i=\ip{F_i}{w}$ as in
Section~\ref{sec:preliminaries}. The equation $D\mathcal G_F[w]=h$
is equivalent to
\begin{equation}\label{iv-variation}
 2\ip{F_{ij}}{w}=\partial_i \omega_j+\partial_j \omega_i-h_{ij}.
\end{equation}
Contracting with $Q$ and using $Q^{ij}F_{ij}+\gamma^jF_j=0$ gives
the compatibility equation~\eqref{eq:tangential-compatibility} in coordinates
\begin{equation}\label{iv-compatibility}
 Q^{ij}\partial_i \omega_j+\gamma^j \omega_j=\tfrac12 Q^{ij}h_{ij}.
\end{equation}
Since $d\ne0$, we can use $s^i=Q^{ij}\omega_j$ as our unknowns. With
$\eta=Q^{-1}f$ as in~\eqref{iv-cleared} and $P_i=\partial_i+\eta_i$,
the left side of~\eqref{iv-compatibility} is $\mathcal D s=P_t s^t+P_x s^x$.

Taking $s^t=P_x u$ and $s^x=-P_t u$ cancels the second derivatives
of $u$. In fact,
\begin{equation*}
 \mathcal D s=[P_t,P_x]u=(\partial_t\eta_x-\partial_x\eta_t)u.
\end{equation*}
Where the curl is nonzero this gives $u$ by division. To allow for
its zeros we use further commutators, now with multiplication by
$T$ and its successive $x$-derivatives.
For a scalar $v$, let $M_v$ denote multiplication by $v$. Set
$n_j=\partial_x^jT$ and define column operators
\begin{align*}
 R_0&=\binom{P_x}{-P_t}M_{d^2},&
 R_{j+1}&=\binom{0}{M_{n_j}}-R_j P_x .
\end{align*}
By~\eqref{iv-cleared}, $\mathcal D R_0=[P_t,P_x]M_{d^2}=M_T$.
If $\mathcal D R_j=M_{n_j}$, then
$\mathcal D R_{j+1}=P_x M_{n_j}-M_{n_j}P_x=M_{n_{j+1}}$.
Since $S>0$, at least one of $n_0,\ldots,n_J$ is nonzero at each
point. Combining these identities gives
\begin{equation}\label{iv-div-inverse}
 \mathcal D\left(\sum_{j=0}^J R_j M_{n_j/S}\right)=1.
\end{equation}
Apply the column in parentheses to $\frac12Q^{ij}h_{ij}$ to obtain
$s$, and set $\omega=Q^{-1}s$. Solve for $w$ by prescribing, in order, its
pairings with $F_t,F_x,F_{tt},F_{tx}$ as
\begin{equation*}
 \omega_t,\qquad \omega_x,\qquad \partial_t \omega_t-\tfrac12 h_{tt},
 \qquad \tfrac12(\partial_t \omega_x+\partial_x \omega_t-h_{tx}).
\end{equation*}
Since $\Delta\ne0$, these conditions determine $w$ uniquely and
give~\eqref{iv-variation} in the $tt$ and $tx$ entries.
The contraction of the three equations is
\eqref{iv-compatibility}, already satisfied. Since $Q^{xx}=1$,
the $xx$ entry follows as well.

For fixed $J$ this constructs one rational differential operator.
The functions $d,\eta,T$ use map derivatives through orders two,
three and four. The column $R_j$ has order at most $j+1$ and its
coefficients use derivatives of $F$ through order $j+3$.
The multiplier $n_j/S$ uses derivatives through order $J+4$.
Including its differentiation by $R_j$ and the final derivative of $\omega$
allows $q=J+2$ and $j_0=2J+6$.

We now turn to the approximations $F=F_{L,N}$ and first obtain lower
bounds for $|\Delta|$ and $|d|$. At a point where $\partial_\theta\phi=0$,
the leading term of $F_{xx}$ vanishes. We therefore estimate both determinants
using the transverse twist and, for the second, the Gauss equation.

On each strip write $\mathbf e=\mathbf e(\phi)$
and let $\mathbf e_\perp$ be its positive quarter turn in $E_\Gamma^\perp$.
In view of~\eqref{os-twist} we can fix
$\Omega$ so that
\begin{equation}\label{iv-twist-bound}
 (R/a)\phi_t>3
\end{equation}
everywhere. We use the scaled frame
\begin{equation}\label{iv-scaled}
 \left(F_t,\ \frac{F_x}{a},\ aF_{tt},\ \frac{F_{tx}}a\right)
 =\left(Y,\ \frac{ce_1+R\mathbf e}a,\ aC,\
              \frac{R'\mathbf e+R\phi_t \mathbf e_\perp}a\right)+o(1).
\end{equation}
Here and below the errors tend to zero uniformly over all strips
as $N\to\infty$ for fixed $L\ge4$, together with all derivatives
in $(t,\theta)$ up to any fixed order. Indeed, by~\eqref{os-profbounds} and
\eqref{os-slow}, $F_t-Y=O_L(N^{-1}a^{-6})$ and
$F_x-X=O_L(N^{-1}a^{-4})$ with the same control of derivatives. Also
\begin{equation}\label{iv-xx}
 \frac{F_{xx}}{ak}=\frac Ra\phi_\theta \mathbf e_\perp+o(1).
\end{equation}
The splitting $E_\Gamma\oplus E_\Gamma^\perp$ gives
\begin{equation*}
 \frac{|\Delta|}{a}
 =|\det_{E_\Gamma}(Y,aC)|\,(R/a)^2\phi_t+o(1).
\end{equation*}
Thus~\eqref{os-frame} and
\eqref{iv-twist-bound} give a uniformly bounded inverse and
$|\Delta|\ge c_1 a$ for some $c_1>0$.

Put $A=\alpha_{tt}$ and $M=\alpha_{tx}$. The distance of $F_{tx}/a$ from
the span of the first three vectors in~\eqref{iv-scaled} is
$(R/a)\phi_t+o(1)$, since their limiting span is
$E_\Gamma\oplus\R\mathbf e$. Consequently
\begin{equation*}
 |A|\le C_L/a,\qquad
 |\operatorname{proj}_{A^\perp}M|>2a
\end{equation*}
for large $N$. These estimates also hold at points where
$\partial_\theta\phi=0$ and the leading term in~\eqref{iv-xx} vanishes.

To see that the relation $Q$ remains invertible at these points,
we use the Gauss equation. By~\eqref{os-defect} the metric error
through order two is at most $C_L N^{2-L}a^{18-5L}=o(1)$.
At any point with $t=t_0$ use the constant rescaling
$y=a(t_0)x$. At that point $g_{\HH}$ and its derivatives through order
two are uniformly bounded in $(t,y)$, and its determinant is one.
Since $\partial_y=a(t_0)^{-1}\partial_x$ and $a(t_0)\ge1$, the same
error bound holds in these coordinates. Hence $K(G_F)$ tends
uniformly to $-1$ and $\det(m_{ij})/a^2$ tends uniformly
to one in the original coordinates. Substituting
$\alpha_{xx}=-Q^{tt}A-2Q^{tx}M$ in the Gauss equation
\eqref{eq:pre-gauss} gives
\begin{equation*}
 -d|A|^2=K(G_F)\det(m_{ij})+|M+Q^{tx}A|^2 .
\end{equation*}
The right hand side is greater than $2a^2$ for large $N$ by the
estimate on the component of $M$ perpendicular to $A$.
In particular $-d\ge c_2a^4$ for some $c_2>0$.

It remains to bound the number of commutators uniformly over the
whole plane. At points where $\partial_\theta\phi=0$, we used the
transverse rotation and the Gauss equation to control the two
determinants despite the vanishing of the leading term in~\eqref{iv-xx}.
We now use the existence of such points on each parallel to show
that the leading term of $T$ in angular coordinates cannot vanish
identically on any parallel.

Denote by a tilde the quantities in the coordinates $(t,\theta)$,
with $\theta=kx$ and $\widetilde Q^{\theta\theta}=1$.
By~\eqref{iv-global-frame},
\begin{equation}\label{iv-scaling}
 Q^{tt}=k^2\widetilde Q^{tt},\quad Q^{tx}=k\widetilde Q^{t\theta},
 \quad \gamma^t=k^2\widetilde\gamma^t,\quad \gamma^x=k\widetilde\gamma^\theta .
\end{equation}

\begin{lemma}\label{iv-type}
There exist an integer $J\ge0$ and $\eta_0>0$ such that for every
fixed $L\ge4$ and all sufficiently large $N$,
\begin{equation*}
 \sum_{j=0}^J|\partial_\theta^j\widetilde T|^2\ge\eta_0
\end{equation*}
on every strip.
\end{lemma}

\begin{proof}
Express $-F_{xx}/(ak)$ in the frame~\eqref{iv-scaled}. Its
coefficients, by~\eqref{iv-global-frame}, are
\begin{equation*}
 \frac{k}{a}\widetilde\gamma^t,\qquad
 \widetilde\gamma^\theta,\qquad
 \frac{k}{a^2}\widetilde Q^{tt},\qquad
 2\widetilde Q^{t\theta}.
\end{equation*}
By~\eqref{iv-xx} and the uniform bound on the inverse of the
scaled frame, these coefficients are bounded together with all
derivatives in $(t,\theta)$ up to any fixed order. Since $a^2/k=o(1)$,
the entries $\widetilde\gamma^t$
and $\widetilde Q^{tt}$ tend to zero.
Taking the $\mathbf e_\perp$ and $\mathbf e$ components in~\eqref{iv-xx} gives
\begin{equation*}
 \widetilde Q=Q^0+o(1),\qquad
 Q^0=\begin{pmatrix}0&b\\ b&1\end{pmatrix},\qquad
 b=-\frac{\phi_\theta}{2\phi_t},\qquad
 \widetilde\gamma=\gamma^0+o(1),\qquad
 \gamma^0=(0,-2bR'/R).
\end{equation*}
The uniform frame bound gives convergence after any fixed number
of differentiations in $(t,\theta)$. Thus we may compute the leading term $T^0$ of
$\widetilde T$ by substitution in~\eqref{iv-curl}, which involves
no division by $\det Q^0$.

Where $b\ne0$ the leading one-form
$\eta^0=(Q^0)^{-1}(\gamma^0-\divv Q^0)$ in~\eqref{iv-cleared} satisfies
\begin{equation*}
 \eta^0+\dd\log\bigl(R^2|b|\bigr)=-\partial_\theta(1/b)\,\dd t .
\end{equation*}
Indeed, the two entries of $\gamma^0-\divv Q^0$ are
$-\partial_\theta b$ and $-2bR'/R-\partial_t b$.
Taking the exterior derivative and using $\det Q^0=-b^2$, we obtain
\begin{equation}\label{iv-limit-curl}
 T^0=b^4\partial_\theta^2(1/b)
    =b\bigl(2(\partial_\theta b)^2-b\,\partial_\theta^2b\bigr).
\end{equation}
The last expression extends continuously across the zeros of $b$
and vanishes there.

On each parallel $\phi$ is a nonconstant periodic real function.
Thus $b$ has both a zero and a nonzero value. If $T^0$ vanished
identically, $1/b$ would be affine on each component of
$\{b\ne0\}$ by~\eqref{iv-limit-curl}. This is impossible since
$1/b$ is unbounded at a finite endpoint of such a component.

Finally, $b$ depends only on $\theta$ and the pair $(s,s')$,
which ranges over a compact set by the choice of $\chi$. For
every such pair $b$ is analytic in $\theta$ by~\eqref{os-twist}.
Thus some angular derivative of $T^0$, possibly of order zero,
is nonzero at each point. Compactness gives a finite subcover
by the open sets where these derivatives are nonzero. If we take
$J$ to be the largest order in the subcover, the sum of squares
through order $J$ has a positive minimum. Uniform convergence
in these orders proves the lemma.
\end{proof}

We are now ready to prove Proposition~\ref{prop:inverse}.

\begin{proof}[Proof of Proposition~\ref{prop:inverse}]
Choose $\Omega$ as in~\eqref{iv-twist-bound} and let $J$ be given
by Lemma~\ref{iv-type}. The construction above gives a differential
right inverse of order at most $J+2$ wherever $\Delta d S\ne0$.
It follows from~\eqref{iv-scaling} that $d=k^2\widetilde d$ and
$\eta=\widetilde\eta_t\,\dd t+k\widetilde\eta_\theta\,\dd x$.
Thus~\eqref{iv-cleared} gives $T=k^5\widetilde T$ and
$\partial_x^jT=k^{5+j}\partial_\theta^j\widetilde T$.
By Lemma~\ref{iv-type}, $S\ge\eta_0 k^{10}$.

The frame equation~\eqref{iv-global-frame} and the inverse
in~\eqref{iv-div-inverse} involve division only by numerical
constants and by $\Delta,d,S$, all three of which are bounded
away from zero. When clearing a
denominator $A/B$ retain the factors already used in $B$. Then
$|A|=|A/B|\,|B|$ gives a lower bound for the new polynomial divisor.
Differentiation introduces only powers of the same denominators.
Since $J$ is fixed independently of $L$, this gives the required
rational operator of fixed order.
\end{proof}

\section{Analytic correction of the metric}\label{sec:correction}

We can now solve the linearized equation at our smooth embeddings.
It remains to obtain both the exact metric and real analyticity.
Increasing the frequency alone cannot give the desired embedding.
For fixed $L$, estimates~\eqref{os-profbounds},~\eqref{os-defect}
and~\eqref{os-slow} give two uniform limits as $N\to\infty$,
\begin{equation*}
 F_{L,N}\longrightarrow F_0,\qquad
 G_{F_{L,N}}\longrightarrow g_{\HH}.
\end{equation*}
Since the limiting map is the original short embedding, we fix
one sufficiently accurate approximation and correct it.

Although Lemma~\ref{iv-type} uses analyticity in $\theta$, the changes
of frequency in Section~\ref{sec:profiles} prevent $F_{L,N}$ from being
real analytic in $(t,x)$ for large $N$. Indeed, in the interior of
each real strip, $F_{L,N}-cx e_1$ has period $2\pi/k$ in $x$. Analytic continuation
would give all these periods on the whole plane. Since they tend
to zero, the oscillating part would be independent of $x$. This
would give $|\partial_x F_{L,N}|=c$, contrary to~\eqref{os-defect}
for large $N$.

We smooth $F_{L,N}$ once, before starting the Newton iteration.
A Gaussian of fixed width would average over arbitrarily many
periods toward either end. We take its width small compared with
the local period and multiply it by a polynomial so as to reproduce
the Taylor polynomial of the map up to a prescribed order. This
keeps the error in the metric small and preserves the lower bounds
we need for the denominators of the right inverse.

At each Newton step we differentiate the error to obtain the
correction. By Cauchy's estimates we can do this at the expense
of shrinking the complex neighborhood. The quadratic error
of Section~\ref{sec:preliminaries} allows us to choose the successive
losses of width so that a neighborhood of every real point remains.
For the analytic implicit function method see
Nash~\cite{Nash66} and Gromov~\cite{Gromov72}. For a smooth correction
on closed surfaces see OpenAI~\cite[Proposition~5.1]{OpenAI}.

Write $p=(t,x)$ in the real plane and put
\begin{equation*}
 W(p)=N(2+\cosh t)^8,\qquad N\ge2.
\end{equation*}
At a complex point $z$ we write $W(z)=W(\operatorname{Re}z)$ for estimates.
We use the complex bilinear extension of the Euclidean dot product in
$(G_f)_{ij}=\partial_i f\cdot\partial_j f$. Absolute values in
estimates are the usual norms of complex vectors or arrays. We denote by
$D^r$ the array of coordinate derivatives of order $r$ and by $J^r_*f$
the derivatives of orders $1,\ldots,r$. The exclusion of the value of $f$
from this jet allows the maps to grow along the translation direction.

The order of the right inverse in Proposition~\ref{prop:inverse}
is independent of the number of profiles. Before choosing $L$, we can
therefore determine how many derivatives of the metric error we will
need to control and how rapidly they must decay at both ends.

\begin{proposition}\label{prop:correction}
Let $g$ be a real symmetric tensor on $\R^2$ and let $F_{L,N}$ be a family
of smooth maps from $\R^2$ to $\R^4$. Suppose the following conditions hold
for all sufficiently large $L$ and, for each such $L$, all sufficiently
large $N$.
\begin{enumerate}
\item The tensor $g$ is holomorphic on a fixed complex strip about
$\R^2$. For some $c_0\ge0$ and every $r$ one has
\begin{equation*}
 |D^r g(z)|\le C_r W(z)^{r+c_0}\quad(r\ge0),\qquad
 |D^r F_{L,N}(p)|\le C_{L,r}W(p)^{r+c_0}\quad(r\ge1).
\end{equation*}
For every integer $m\ge0$ and $A>0$ one can choose $L$ in the
above range so that
\begin{equation}\label{ac-real-error}
 \max_{0\le r\le m}|D^r(g-G_{F_{L,N}})(p)|
 \le C_{L,m,A}W(p)^{-A}\qquad(p\in\R^2)
\end{equation}
for all sufficiently large $N$.
\item There is a differential operator
\begin{equation*}
 R_f h=\sum_{|\sigma|\le q}A_\sigma(J_*^{j_0}f)\,\partial^\sigma h,
 \qquad j_0\ge1,
\end{equation*}
whose coefficients are fixed real rational functions. Wherever their
specified denominators are nonzero, the differential identity
$D\mathcal G_f[R_f h]=h$ holds. At $F_{L,N}$ the absolute values of these
denominators are at least $c_L W^{-D}$ for a fixed $D\ge0$. The operator,
the orders $j_0,q$ and the exponents $c_0,D$ are independent of $L$.
\end{enumerate}
For every $A_0>0$ one can choose $L$ and then, for each sufficiently large
$N$, a real analytic $\widehat F\colon\R^2\to\R^4$ such that
\begin{equation}\label{ac-final}
 G_{\widehat F}=g,\qquad
 |\widehat F-F_{L,N}|+|D(\widehat F-F_{L,N})|\le C_L W^{-A_0}.
\end{equation}
\end{proposition}

\begin{proof}
All the estimates below are uniform in $p\in\R^2$. Constants denoted
by $C_L$ may also depend on the finite orders and exponents fixed in the
proof. Before smoothing $F_{L,N}$ and starting the iteration, we will
need to control the denominators under perturbations of
$J_*^{j_0}F_{L,N}(p)$. On the complex unit ball about this point,
every numerator, denominator and first derivative of a denominator
is bounded by $C_L W(p)^M$ for
some $M$ independent of $L$. This follows by evaluating finitely many
polynomials on a ball of radius $1+C_{L,j_0}W^{j_0+c_0}$ about zero,
increasing the constant to include the lower derivatives. Integration along
complex line segments now gives $d,P\ge0$ independent of $L$ and
$\kappa_L>0$ such that
\begin{equation}\label{ac-jet-margin}
 |J-J_*^{j_0}F_{L,N}(p)|\le\kappa_L W(p)^{-d}
 \quad\Longrightarrow\quad |A_\sigma(J)|\le C_L W(p)^P.
\end{equation}
Indeed, taking $d>M+D$ and decreasing $\kappa_L$ keeps every denominator
above half its real lower bound in absolute value.

We first construct a holomorphic approximation to $F_{L,N}$.
Fix an integer $b>j_0+c_0+d+3$ and choose $E$ so large that
\begin{equation}\label{ac-weight-choice}
 E>2\{P+b(q+1)\},\qquad
 E>P+b(q+j_0)+\max(d,A_0)+1.
\end{equation}
The complex neighborhoods to be used are
\begin{equation*}
 \mathcal D_s=\{z\in\C^2:\ |\operatorname{Im}z|_\infty
                   <sW(z)^{-b}\},\quad 0<s\le1.
\end{equation*}
Define $\delta(\zeta)=[N(2+\cosh\zeta)^8]^{-b}$. On a fixed narrow strip
about the real line, $|\delta(\zeta)|$ is comparable to
$\delta(\operatorname{Re}\zeta)$ and $|\arg\delta(\zeta)|<\pi/8$.
Indeed, the logarithmic derivative of $2+\cosh\zeta$ is uniformly bounded
on a sufficiently narrow strip and $\delta$ is positive on the real axis.
For real $p$, abbreviate $\delta_p=W(p)^{-b}$.

Let $m>j_0+1$ be an integer to be fixed below. There is a real polynomial
$H_m$ of degree at most $m$ for which $K_m(v)=H_m(v)e^{-v\cdot v}$ satisfies
\begin{equation*}
 \int_{\R^2} K_m(v)B(v)\,\dd v=B(0)
 \quad\text{for all polynomials $B$ of degree at most $m$}.
\end{equation*}
This represents evaluation at zero under the positive definite Gaussian
inner product on the finite-dimensional polynomial space. Writing
$F=F_{L,N}$, define
\begin{equation}\label{ac-smoothing}
 f(z)=\int_{\R^2}\delta(z_1)^{-2}
   K_m\!\left(\frac{z-u}{\delta(z_1)}\right)F(u)\,\dd u.
\end{equation}
The integral defines a holomorphic map where $z_1$ lies in the
chosen strip (with real values on $\R^2$). On compact subsets the
Gaussian has uniform quadratic decay in $|u|$, whereas the first
derivative bound on $F$, integrated along real line segments, gives
at most exponential growth.
If $F$ is a polynomial of degree at most $m$, the integral
in~\eqref{ac-smoothing} equals $F(z)$. This follows on $\R^2$ by a real change of variables
and then throughout the strip by holomorphic continuation.

Let $T_p^m F$ be the degree-$m$ real Taylor polynomial, evaluated also at
complex points. Since $|\partial_t\log W|\le8$, the real Taylor formula
gives
\begin{equation*}
 |F(u)-T_p^m F(u)|\le C_{L,m}W(p)^{m+1+c_0}
 e^{C_m|u-p|}|u-p|^{m+1}.
\end{equation*}
For $|z-p|_\infty\le 4\delta_p$ the absolute value of the kernel,
including the prefactor in~\eqref{ac-smoothing}, is bounded by
\begin{equation*}
 C_m\delta_p^{-2}(1+|u-p|/\delta_p)^m
             \exp(-c|u-p|^2/\delta_p^2).
\end{equation*}
Here the real and imaginary parts of $z-p$ are $O(\delta_p)$, and the
sector bound on $\delta(z_1)$ gives a positive quadratic coefficient in
the real part of $(z-u)\cdot(z-u)/\delta(z_1)^2$. Increase $N$ so that
these polydisks lie in the fixed strip. Subtract the reproduced polynomial
under the integral, rescale $u-p$ by $\delta_p$, and apply Cauchy's
inequalities on smaller polydisks. For $0\le r\le j_0$ this yields
\begin{equation}\label{ac-smoothing-est}
 |D^r(f-T_p^m F)(z)|
 \le C_{L,m}W(p)^{m+1+c_0-b(m+1)+br},
 \qquad |z-p|_\infty\le2\delta_p.
\end{equation}
In particular the approximation of the value is uniform in $x$, even
for a reference map containing an unbounded linear function of $x$.

Before applying Newton's method, we will need to bound the metric
error $g-G_f$ on $\mathcal D_1$. To do so, we use the real-variable
estimates for $g-G_F$ through order $m-1$.
The metric of the Taylor polynomial $\mathcal P=T_p^mF$ agrees
with the metric of $F$ through this order at $p$. In particular
\begin{equation*}
 T_p^{m-1}\bigl(g-G_{\mathcal P}\bigr)
   =T_p^{m-1}\bigl(g-G_F\bigr).
\end{equation*}
Write $W=W(p)$, $\beta=1+c_0$ and $\tau=W\delta_p=W^{1-b}$.
On $|z-p|_\infty\le2\delta_p$ the term of degree $j$ in $D\mathcal P$
is $O_L(W^\beta\tau^j)$. Consequently the terms of degree at
least $m$ in $G_{\mathcal P}$ are $O_L(W^{2\beta}\tau^m)$.
The Taylor remainder of $g$ has the same bound by the hypothesis
on $D^m g$. Also $D(f-\mathcal P)=O_L(W^\beta\tau^m)$
by~\eqref{ac-smoothing-est}. We conclude that
\begin{equation*}
 g(z)-G_f(z)
 =T_p^{m-1}\bigl(g-G_F\bigr)(z)
     +O_L(W^{2\beta}\tau^m).
\end{equation*}

Choose $m$ so large that $2\beta-m(b-1)\le -E-1$ and the exponent
in~\eqref{ac-smoothing-est} is at most $-\max\{d+1,A_0+1\}$
for $0\le r\le j_0$. Then choose $L$ by~\eqref{ac-real-error}
through order $m-1$ with $A=E+1$ so that the Taylor polynomial in
the last display is $O_L(W^{-E-1})$. Moreover, for $1\le r\le j_0$
the nonconstant terms of $D^r\mathcal P$ are $O_L(W^{r+c_0}\tau)$,
which is $O_L(W^{-d-1})$ by the choice of $b$. Taking
$p=\operatorname{Re}z$ and using~\eqref{ac-smoothing-est} gives
\begin{align}
 |g-G_f|&\le C_L W^{-E-1} &&\text{on }\mathcal D_1,\label{ac-initial-error}\\
 |J_*^{j_0}f(z)-J_*^{j_0}F(\operatorname{Re}z)|
 &\le \tfrac12\kappa_L W^{-d} &&\text{on }\mathcal D_1\label{ac-initial-jet}
\end{align}
after increasing $N$. At $z=p$ the Taylor polynomial agrees with $F$
through order $m$, so~\eqref{ac-smoothing-est} also bounds $f-F$ and
its first derivative by $C_L W^{-A_0-1}$ on the real plane.

We now apply Newton's method on shrinking complex neighborhoods.
If $1/2\le s'<s\le1$, the polydisk centered at $z\in\mathcal D_{s'}$ of
radius $c_b(s-s')W(z)^{-b}$ is contained in $\mathcal D_s$. To see this,
put $r=c_b(s-s')W(z)^{-b}$. On this polydisk the allowed width in
$\mathcal D_s$ is at least $s W(z)^{-b}e^{-8br}$, while the imaginary
parts have size at most $s'W(z)^{-b}+r$. Taking $c_b(1+8b)<1$ suffices.
The weights on the polydisk are comparable with the weight at its center.
Cauchy's inequalities consequently give, for holomorphic $u$ and fixed
$e\in\R$,
\begin{equation}\label{ac-cauchy}
 |D^r u(z)|\le C_{r,e,b}(s-s')^{-r}W(z)^{-e+br}
           \sup_{\mathcal D_s}W^e|u|\qquad (z\in\mathcal D_{s'}).
\end{equation}

Take $s_j=1/2+2^{-j-1}$, $f_0=f$, and set
\begin{equation*}
 e_j=g-G_{f_j},\quad \eta_j=\sup_{\mathcal D_{s_j}}W^E|e_j|,
 \qquad h_j=R_{f_j}e_j,\quad f_{j+1}=f_j+h_j.
\end{equation*}
Suppose that $J_*^{j_0}f_j(z)$ belongs to the ball in
\eqref{ac-jet-margin} at $\operatorname{Re}z$ on $\mathcal D_{s_j}$.
The denominators of $R_{f_j}$ then do not vanish, so $h_j$ is
holomorphic there. Since $R$ has real coefficients,
$f_j,e_j,h_j$ are real on the real plane by induction, and there
$D\mathcal G_{f_j}[h_j]=e_j$. Since both sides are holomorphic,
the identity theorem extends their equality first in $t$ at fixed
real $x$ on its connected variable-width strip, then in $x$ at
fixed complex $t$ on its horizontal strip.
Apply~\eqref{ac-cauchy} first to the
order-$q$ derivatives of $e_j$ on the intermediate domain of width
$(s_j+s_{j+1})/2$, using~\eqref{ac-jet-margin} to bound the coefficients.
Apply it again to the resulting holomorphic function $h_j$. For
$0\le r\le j_0$ this gives
\begin{equation}\label{ac-step-bound}
 |D^r h_j(z)|\le C_L 2^{j(q+r)}
 W(z)^{-E+P+b(q+r)}\eta_j\qquad(z\in\mathcal D_{s_{j+1}}).
\end{equation}
The exact differential identity and the quadratic formula for the metric
give $(e_{j+1})_{ik}=-\partial_i h_j\cdot\partial_k h_j$.
Thus~\eqref{ac-weight-choice} and~\eqref{ac-step-bound} imply
\begin{equation*}
 \eta_{j+1}\le C_L B^j\eta_j^2,\qquad B=2^{2(q+1)}.
\end{equation*}

For completeness, $v_j=C_L B^{j+1}\eta_j$ satisfies $v_{j+1}\le v_j^2$
whenever the preceding steps are defined. By~\eqref{ac-initial-error},
$\eta_0\le C_L/N$, so we can take $N$ large enough that $v_0\le1/2$.
The majorant $v_0^{2^j}$ bounds each partial sum of
$\sum_{j\ge0}2^{j(q+j_0)}\eta_j$ by $C_L\eta_0$, independently of
the number of steps already defined.
By~\eqref{ac-weight-choice} and~\eqref{ac-step-bound}, after increasing
$N$, the corresponding partial sums of the derivatives of the
corrections $h_j$ of orders $1,\ldots,j_0$ have norm less than
$\frac12\kappa_LW^{-d}$. This closes the induction by~\eqref{ac-initial-jet}.
The partial sums of the corrections $h_j$ and their first derivatives
are bounded by $C_L W^{-A_0}$.

The series $f+\sum_{j\ge0}h_j$ converges locally uniformly on
$\mathcal D_{1/2}$, an open neighborhood of every real point. Its sum is
holomorphic there and is real on $\R^2$, because each term has this
property. The first derivatives converge locally uniformly and
$e_j\to0$, so the restriction $\widehat F$ of the sum to $\R^2$ induces
$g$. The estimate for $\widehat F-F$
in~\eqref{ac-final} follows by adding the initial smoothing error.
The exponents $d,P,b,E$ and the Taylor degree $m$ were all fixed before
$L$. Only the constants and the final threshold on $N$ depend on that
choice of $L$.
\end{proof}

\section{Proof of Theorem A}\label{sec:mainproof}

We apply the analytic correction to the graphs for which we
constructed the differential inverse. To retain properness and
injectivity it suffices to keep the total change of the first
derivatives within the bound of Proposition~\ref{prop:projection}.

\begin{theoremA}
\planetheorem
\end{theoremA}

\begin{proof}
Fix $0<c<1$ and choose the twist as in
Proposition~\ref{prop:inverse}. We apply
Proposition~\ref{prop:correction} to $F_{L,N}$ for $L\ge4$, with
$g=g_{\HH}$ in the coordinates of~\eqref{os-target} and $a(t)=\cosh t$.

The functions $\rho=\tanh(t/2)$ and $1/a$ are holomorphic and
bounded on $|\operatorname{Im}t|<1/2$. Since
$1+(1-c^2/a^2)\rho^2$ is at least one on the real line and has
bounded derivative on a smaller strip, its real part stays positive
on a fixed strip. Thus $q$ and $p=q\rho$ are bounded and holomorphic
there. Since $|a(t)|\le\cosh(\operatorname{Re}t)$, Cauchy's estimates
on a narrower strip give the required bounds for~\eqref{os-target}.
Proposition~\ref{prop:approx} gives the required bounds for the
derivatives of $F_{L,N}$ of order $r\ge1$. Given a derivative order
$m$ and a decay exponent $A>0$,
\eqref{os-defect} bounds every derivative of the defect through order $m$
by $C_{L,m,A}W^{-A}$ as soon as
\begin{equation*}
 5L\ge8(m+A)+2,
\end{equation*}
since $W=N(2+a)^8$ and $a\ge1$. Proposition~\ref{prop:inverse} gives
the differential right inverse and the required lower bounds on
its denominators for this same family.

Take $A_0=2$ in Proposition~\ref{prop:correction}. For the resulting
$L\ge4$ and all sufficiently large $N$, the analytic map $\widehat F$
induces $g_{\HH}$ and satisfies
\begin{equation*}
 |\widehat F-F_{L,N}|+|D(\widehat F-F_{L,N})|
 \le C_L W^{-2}\le C_L N^{-2}a^{-16}.
\end{equation*}
For sufficiently large $N$, this estimate implies~\eqref{os-tolerance},
so Proposition~\ref{prop:projection} gives a proper embedding. Finally,
$\beta(t)=\int_0^t cp(u)a(u)^{-2}\,\dd u$ is real analytic.
Composing $\widehat F$ with $(t,s)\mapsto(t,s-\beta(t))$ gives the
claimed proper real analytic isometric embedding in the original
Fermi coordinates.
\end{proof}

It is not difficult to see that, even with $L$ fixed, different
choices of $N$ can yield real analytic isometric embeddings with
noncongruent images.

\begin{corollary}\label{cor:noncongruent-embeddings}
Let $E$ be an affine two-plane in $\R^4$ and let $\varepsilon>0$.
There are infinitely many proper real analytic isometric embeddings
of $\HH^2$ into $\R^4$ whose images are pairwise noncongruent and
lie in the $\varepsilon$-neighborhood of $E$.
\end{corollary}

\begin{proof}
By a rigid motion we may take $E=E_\Gamma$. Let $\pi_{E_\Gamma^\perp}$
denote the orthogonal projection onto $E_\Gamma^\perp$. Fix $L$ as
above and write
$\Sigma_N=\widehat F(\R^2)$ for each sufficiently large $N$.
Since $\Gamma_N$ lies in $E_\Gamma$ and $k\asymp Na^8$, \eqref{os-ansatz}
and~\eqref{os-profbounds} give $|\pi_{E_\Gamma^\perp} F_{L,N}|\le C_L/N$.
By~\eqref{ac-final} the Gaussian smoothing and the Newton iteration
together move each point by at most $C_L/N^2$.
Thus $|\pi_{E_\Gamma^\perp} p|\le C_L/N$ for every $p\in\Sigma_N$.

Suppose that $\Sigma_{N_j}=Q_j\Sigma+b_j$ for a fixed surface $\Sigma$,
where $N_j\to\infty$, $Q_j\in O(4)$ and $b_j\in\R^4$.
By compactness of $O(4)$ we may assume that $Q_j\to Q\in O(4)$.
For any $p,p_0\in\Sigma$ we have
\begin{equation*}
 |\pi_{E_\Gamma^\perp} Q_j(p-p_0)|
 \le |\pi_{E_\Gamma^\perp}(Q_jp+b_j)|+|\pi_{E_\Gamma^\perp}(Q_jp_0+b_j)|
 \le 2C_L/N_j.
\end{equation*}
Letting $j\to\infty$ gives $\Sigma\subset p_0+Q^{-1}E_\Gamma$, contrary to
$K_\Sigma=-1$. Thus each congruence class occurs only finitely often,
whereas $\Sigma_N$ lies in the prescribed neighborhood for all large $N$.
\end{proof}

\part*{Part II. Smooth immersions with bounded second fundamental form}
To obtain the uniform bounds in Theorem~\ref{thm:hyperbolic-immersion}
we repeat a single strip by isometries. Periodicity along
the horospheres then reduces the estimates to a compact set.

Consider first the metric $\dd t^2+e^{2t}\,\dd x^2$ of $\HH^2$.
For $a>0$ the surface of revolution
\begin{equation*}
 (t,x)\longmapsto\bigl(ae^t e^{ix/a},Z(t)\bigr)\in\C\oplus\R,
 \qquad Z'(t)=\sqrt{1-a^2e^{2t}},
\end{equation*}
induces this metric wherever $ae^t<1$. Since the meridians have
unit speed, the derivative of the radius cannot exceed one.
Thus this construction breaks down when $ae^t$ reaches one.

Before this happens we replace $ae^t e^{ix/a}$ by
$-(ae^t/3)e^{-3ix/a}$. Tripling the angular speed while dividing
the radius by three preserves the speed $e^t$ along each parallel
and reduces the derivative of the radius to $ae^t/3$.
We take $Z'(t)=\sqrt{1-a^2e^{2t}/9}$ on this second surface.
The change of winding postpones the same obstruction from
$t=\log(1/a)$ to $t=\log(3/a)$. We therefore need a transition
that we can repeat by isometries.

We seek an isometric immersion of a strip into $\R^4$ agreeing with
the two surfaces of revolution on open collars. Both parametrizations
have period $2\pi a$ in $x$. Real analyticity would extend the
shorter period $2\pi a/3$ of the second collar to the first.

At the level $t=t_*$ the first circle has radius $\epsilon=ae^{t_*}$.
We take this radius as the unit of length and write $t=t_*+\epsilon u$,
$x=a\theta$, so that the common period in $\theta$ is $2\pi$.
In these coordinates
\begin{equation*}
 \dd t^2+e^{2t}\,\dd x^2
 =\epsilon^2\bigl(\dd u^2+e^{2\epsilon u}\,\dd\theta^2\bigr).
\end{equation*}
As $\epsilon\to0$, the rescaled metric tends to the flat product
metric on a fixed compact annulus. The two prescribed angular curves
still differ in their winding, so even for the flat metric we must
join a circle traversed once to a smaller circle traversed three
times in the opposite direction. We will then adjust the circular ends
and prescribe the rescaled metric. In higher dimensions we keep
$n-2$ circles in mutually orthogonal planes. Their
contribution to the radial coefficient changes the metric to be
realized in the remaining four coordinates
(see Section~\ref{sec:hyperbolic-space}).

\section{Relative metric correction on an annulus}\label{sec:relative-metric}

We will correct the metric at two stages of the construction, first
to join nearby flat ribbons and then to give the resulting annulus
its prescribed metric. In both
cases the immersion already induces the required metric near the
boundary. To extend the correction smoothly by zero, we need it to
vanish to all orders at both boundary circles. Integration from one
boundary circle would leave a condition at the other. We choose the
tangential field so that~\eqref{eq:tangential-compatibility} can be
solved separately on each parallel. We impose reflection symmetry
so that the integrand on each parallel has zero mean and hence a
periodic primitive.

On $A=[a,b]\times\Sph^1$, where $\Sph^1=\R/(2\pi\Z)$, consider
the reflection $\sigma(u,\theta)=(u,-\theta)$. On $\R^4=\C\oplus\R^2$
put $C(z,v)=(\bar z,v)$. A map $J\colon A\to\R^4$ or a field along it
is \emph{equivariant} if it intertwines $\sigma$ and $C$, i.e.,
$J\circ\sigma=CJ$ for the map and $X\circ\sigma=CX$ for a field $X$.
A tensor $D$ is invariant if $\sigma^*D=D$. A field is \emph{flat at
the boundary} if it vanishes there together with all its derivatives.
As in Section~\ref{sec:preliminaries}, $G_J=J^*g_{\R}$ and
$\alpha_{ij}=(\partial_i\partial_j J)^\perp$ for the immersion under
consideration.

To prove Lemma~\ref{lem:relative-annulus}, we will need two results.
We use Hamilton's submersion theorem to pass from the linearized
equation to the metric correction. Seeley's extension theorem allows
us to work in the space of fields flat at the boundary.

\begin{theorem}[{Hamilton~\cite[Part~III]{Hamilton82}}]
\label{thm:metric-submersion}
Let $\Phi\colon U\to F$ be a smooth tame map from an open subset of a
tame Fr\'echet space $E$ to a tame Fr\'echet space $F$. Suppose that on
a neighborhood of $p\in U$ there is a smooth tame map
$(q,d)\mapsto R_qd$, linear in $d$, satisfying $\dd\Phi_q(R_qd)=d$.
Then $\Phi$ is locally surjective at $p$.
\end{theorem}

\begin{theorem}[{Seeley~\cite{Seeley64}}]\label{thm:extension}
Let $\widehat A$ be the double of $A$. The restriction of smooth
functions on $\widehat A$ to $A$ has a linear right inverse $E$ such
that for every integer $k\geq0$ there is a constant $c_k$ satisfying
\begin{equation*}
 \|Ef\|_{C^k(\widehat A)}\leq c_k\|f\|_{C^k(A)} .
\end{equation*}
\end{theorem}

Indeed, one applies the half-space extension in the normal coordinate
and uses a cutoff in each collar. Tangential derivatives commute with
this extension.

For the ribbons in Section~\ref{sec:flat-ribbons}, the mixed term
$\alpha_{u\theta}$ need not vanish. To apply the lemma a second time,
we will need the first correction to preserve both non-degeneracy
conditions stated below.

\begin{lemma}\label{lem:relative-annulus}
Let $Z\colon A\to\R^4$ be a smooth equivariant immersion such that
$\alpha_{uu}$ and $\alpha_{\theta\theta}$ are linearly independent everywhere.
Suppose that the symmetric contravariant tensor $S$ determined by
\begin{equation}\label{eq:annular-annihilator}
 S^{u\theta}=1,\qquad
 S^{uu}\alpha_{uu}+2\alpha_{u\theta}+S^{\theta\theta}\alpha_{\theta\theta}=0
\end{equation}
is invertible on $A$. Let $J$ be an equivariant immersion and $D$ an
invariant symmetric two-tensor flat at the boundary. If $(J,D)$ is
sufficiently close to $(Z,0)$ in $C^\infty$, there is a smooth
equivariant field $V$ flat at the boundary such that
\begin{equation*}
 G_{J+V}=G_J+D.
\end{equation*}
The immersion $J+V$ may be chosen to satisfy both non-degeneracy
conditions imposed on $Z$.
\end{lemma}

\begin{proof}
We first solve the linearized metric equation at each equivariant
immersion $J$ near $Z$. The diagonal entries of $\alpha_J$ span the
normal plane. Thus the unique relation among the three entries,
up to scale, has a nonzero mixed coefficient. The tensor $S$
in~\eqref{eq:annular-annihilator} is the tensor $Q$ of
Section~\ref{sec:preliminaries} normalized by $S^{u\theta}=1$.
We obtain its remaining entries by inverting the Gram matrix of the
two diagonal normals. By the hypotheses on $Z$ and compactness of
$A$, both this Gram matrix and $S$ remain invertible in a $C^2$
neighborhood of $Z$. Since $-\sigma^*S$ obeys the same defining equations,
$\sigma^*S=-S$.

Let $\nabla$ be the Levi-Civita connection of $G_J$.
For $X=\dd J(Y)+\nu$ with $\nu$ normal, put $\omega=G_J(Y,\cdot)$.
By~\eqref{eq:normal-metric-variation},
\begin{equation*}
 (D\mathcal G_J[X])_{ij}
 =\nabla_i\omega_j+\nabla_j\omega_i-2\ip{\alpha_{ij}}{\nu}.
\end{equation*}
For an invariant symmetric tensor $D$, contraction of
$D\mathcal G_J[X]=D$ with $S$ eliminates $\nu$ by~\eqref{eq:annular-annihilator}.
Write $\omega=v\mu$ for a function $v$ and a one-form $\mu$.
Viewing $S$ as a map from $T^*A$ to $TA$, we see that in
$S^{ij}\nabla_i(v\mu_j)$ the derivative of $v$ is taken along $S\mu$.
To differentiate along the parallel we take $\mu=S^{-1}\partial_\theta$.
Both $S$ and $\partial_\theta$ change sign under reflection, so
$\mu$ is invariant. The scalar equation becomes
\begin{equation*}
 \partial_\theta v+qv=f,\qquad
 q=S^{ij}\nabla_i\mu_j,\qquad f=\tfrac12S^{ij}D_{ij}.
\end{equation*}
Both $q$ and $f$ are odd in $\theta$, since $\sigma$ preserves $G_J$
and $\mu$ and changes the sign of $S$. For an odd periodic function $k$,
its primitive $I_0k(u,\theta)=\int_0^\theta k(u,\eta)\,\dd\eta$ is even
and periodic. Since $I_0q$ is even, $e^{I_0q}f$ is odd and also admits
a periodic primitive. Hence $v=e^{-I_0q}I_0(e^{I_0q}f)$ gives an
invariant solution.

To recover the normal part pointwise, observe that the linear map
$\nu\mapsto-2\ip{\alpha_J}{\nu}$ is injective by independence of the
diagonal entries. Its image is the two-dimensional kernel of contraction
with $S$. The tensor $D_{ij}-\nabla_i\omega_j-\nabla_j\omega_i$ lies in
this kernel and therefore determines a unique equivariant $\nu$.
The resulting variation $R_JD$ satisfies $D\mathcal G_J[R_JD]=D$. If $D$
is flat at the boundary, so are $v,\omega,\nu$. Indeed, differentiation
in $u$ commutes with $I_0$, and the remaining operations are local.

The angular primitive is bounded at every order on the odd subspace,
and the remaining operations are differentiation and smooth substitutions
in jets. Since the Gram determinant and $|\det S|$ have positive lower
bounds on a sufficiently small neighborhood of $Z$, the family
$(J,D)\mapsto R_JD$ is smooth tame with the $C^k$ gradings.
At order $k$ the formula uses at most $k+4$ derivatives of $J$
and $k+1$ of $D$.

We verify that the spaces used here are tame. The smooth functions on
the torus $\widehat A$ form a tame space~\cite[Part~II]{Hamilton82}.
By Theorem~\ref{thm:extension} the space of smooth functions on $A$
is a tame direct summand. Let $r_-$ denote restriction to the other
closed half and $E_-$ the corresponding extension. Then
$\operatorname{Id}-E_-r_-$ is a tame projection onto the functions
vanishing on that half. Restriction to $A$ identifies its range with
the functions flat at the boundary, with inverse given by extension
by zero. This applies componentwise in the product coordinates.
Averaging with the reflection gives tame projections onto the required
symmetry classes.

Let $V$ vary among smooth equivariant fields flat at the boundary.
Consider the smooth tame map
\begin{equation*}
 (J,V)\longmapsto \bigl(J,G_{J+V}-G_J\bigr)
\end{equation*}
on the open set where $J$ and $J+V$ are immersions satisfying the
two non-degeneracy conditions. The second component takes values in
the space of invariant symmetric tensors flat at the boundary.
A right inverse of the derivative sends $(K,D)$ to
\begin{equation*}
 \bigl(K,R_{J+V}\{D-(D\mathcal G_{J+V}-D\mathcal G_J)[K]\}\bigr).
\end{equation*}
Indeed, the expression in braces is flat at the boundary since
every term in the difference contains a derivative of $V$.
The family of right inverses is smooth tame by the preceding
construction. Theorem~\ref{thm:metric-submersion} at $(Z,0)$ gives
the assertion on this open set.
\end{proof}

\section{Flat ribbons along closed curves}\label{sec:flat-ribbons}

We join the two prescribed circles by a smooth family of closed curves
in $\R^3$. Along each curve we construct a ribbon with the flat product
metric. In Section~\ref{sec:warped-annulus} we will interpolate
between nearby ribbons after bending them into $\R^4$ and use
Lemma~\ref{lem:relative-annulus} to correct the metric.

\subsection{The angular curves}

The unit tangents to the two end circles have winding numbers $1$
and $-3$. A deformation through regular closed curves must therefore
leave the plane. To construct a closed curve with a globally defined
Frenet frame, we seek a periodic unit tangent in $\R^3$ with zero
mean and a nowhere vanishing derivative.

Identify $\R^3=\C\oplus\R$ with the orthogonal complement of the
fourth coordinate vector $e_4$ in $\R^4$. We use the same letter $C$
for the restriction of the reflection to $\R^3$. Let $R_\phi$ be
rotation through $\phi$ in $\C$ fixing $e_3$. For $0\leq\lambda\leq\pi/2$
put $E_\lambda=-\cos(2\lambda)e_1-\sin(2\lambda)e_3$ and prescribe
the unit tangent
\begin{equation*}
 T_\lambda(\theta)=R_{-\theta}\bigl(\cos(2\theta)e_2+
                         \sin(2\theta)E_\lambda\bigr).
\end{equation*}
In the rotating frame the tangent traverses a great circle twice.
As $\lambda$ varies from $0$ to $\pi/2$, the plane of this circle
makes a half turn about $e_2$, reversing its orientation. The rotation
$R_{-\theta}$ subtracts one turn at both ends, giving the winding
numbers $2-1=1$ and $-2-1=-3$. Since the vector in parentheses has
speed two and the derivative of $R_{-\theta}$ has operator norm
one, the triangle inequality gives $|T_\lambda'|\geq 2-1=1$.

Writing $c=\cos\lambda$ and $s=\sin\lambda$, we see that $T_\lambda$
has mean zero because it has the periodic primitive
\begin{equation*}
 \gamma_\lambda(\theta)=
 \bigl(c^2 e^{i\theta}-\tfrac13 s^2 e^{-3i\theta},\,
             cs\cos 2\theta\bigr),\qquad
 \theta\in\R/(2\pi\Z).
\end{equation*}
Since $|\gamma_\lambda''|=|T_\lambda'|\geq1$, every curve has a
globally defined Frenet frame, including $\gamma_0=(e^{i\theta},0)$
and $\gamma_{\pi/2}=(-e^{-3i\theta}/3,0)$. Moreover,
$\gamma_\lambda(-\theta)=C\gamma_\lambda(\theta)$, as required
for equivariance in Section~\ref{sec:relative-metric}.

We next thicken each curve to a flat ribbon. Translating the curve
along its binormal would change the angular velocity wherever the
torsion is nonzero.

Fix a curve $\gamma=\gamma_\lambda$. Write $T,N,B$ for its unit tangent,
principal normal and binormal, and use the conventions
$T'=\kappa N$ and $B'=-\tau N$ for curvature and torsion.
For a ruling in the direction $B+pT$, with $p$ a function of arc
length, we have
\begin{equation*}
 (B+pT)'=p'T+(\kappa p-\tau)N.
\end{equation*}
We choose $p=\tau/\kappa$ to cancel the component along $N$.
We absorb the remaining tangential term by changing the angular
parameter. For $|v|$ small define $\eta=\eta(v,\theta)$ and
$Y=Y_\lambda$ by
\begin{equation}\label{eq:rectifying-ribbon}
 \theta=\eta+v p(\eta),\qquad
 Y(v,\theta)=\gamma(\eta)+v\bigl(B(\eta)+p(\eta)T(\eta)\bigr).
\end{equation}
Since the curves depend smoothly on $\lambda$ and $\kappa\geq1$,
$p'$ is uniformly bounded. Choose $v_0>0$ such that $D=1+vp'(\eta)$
is positive for $|v|<v_0$ and all $\lambda$. The first equation then
defines a degree one diffeomorphism of the circle.
Differentiating~\eqref{eq:rectifying-ribbon} gives
\begin{equation*}
 \dd Y=T\bigl((1+vp')\,\dd\eta+p\,\dd v\bigr)+B\,\dd v
       =T\,\dd\theta+B\,\dd v .
\end{equation*}
Thus the ruling at fixed $\eta$ has direction $B+pT$, whereas the
transverse coordinate vector at fixed $\theta$ is $B$. In the
coordinates $(v,\theta)$ we obtain (with the Frenet data evaluated at $\eta$)
\begin{align}
 Y_\theta &= T, & Y_v &= B, \notag\\
 Y_{\theta\theta} &= \frac{\kappa}{D}N, &
 Y_{v\theta} &= -\frac{\tau}{D}N,\qquad
 Y_{vv}=\frac{p\tau}{D}N. \label{eq:ribbon-derivatives}
\end{align}
Thus the metric is $\dd v^2+\dd\theta^2$ and the circle $v=0$ maps to
$\gamma$.

Under reflection we have $T(-\eta)=-CT(\eta)$ and $N(-\eta)=CN(\eta)$.
Since $\det C=-1$, the cross product gives $B(-\eta)=CB(\eta)$.
Differentiating this identity gives $\tau(-\eta)=-\tau(\eta)$.
Hence $p$ is odd and~\eqref{eq:rectifying-ribbon} gives
$Y(v,-\theta)=CY(v,\theta)$.

\subsection{Bending the radial lines}

The ribbon $Y_\lambda$ has the required flat metric, but all three
second derivatives in~\eqref{eq:ribbon-derivatives} are multiples
of $N$. To apply Lemma~\ref{lem:relative-annulus}, we will need a
second normal direction. We obtain it by bending the radial lines
into the fourth dimension. Replacing $v$ by $h(u)$ and adding a fourth
coordinate $z(u)$ preserves the flat product metric whenever
$(h,z)$ has unit speed. A circle gives both nonzero curvature and
a common period for the joins. Fix $0<\delta<v_0$ and set
\begin{equation*}
 h(u)=\delta\cos(u/\delta),\qquad z(u)=\delta\sin(u/\delta),
 \qquad \ell=2\pi\delta .
\end{equation*}
Define $J_\lambda\colon\R\times\Sph^1\to\R^4$, $\ell$-periodic in $u$, by
\begin{equation}\label{eq:bent-ribbon}
 J_\lambda(u,\theta)=Y_\lambda(h(u),\theta)+z(u)e_4 .
\end{equation}

\begin{lemma}\label{lem:flat-references}
Each $J_\lambda$ is a smooth equivariant isometric immersion of
$\dd u^2+\dd\theta^2$. The vectors $\alpha_{uu}$ and $\alpha_{\theta\theta}$ are
linearly independent everywhere, and the tensor $S$ defined
by~\eqref{eq:annular-annihilator} has determinant $-1$.
\end{lemma}

\begin{proof}
Writing $J=J_\lambda$, we obtain from~\eqref{eq:bent-ribbon} that
$J_u=h'Y_v+z'e_4$ and $J_\theta=Y_\theta$. They are orthonormal
by~\eqref{eq:ribbon-derivatives} and $h'^2+z'^2=1$. Equivariance
follows from that of $Y_\lambda$.

Since the metric coefficients are constant, the second derivatives
are normal. In particular,
\begin{equation*}
 \alpha_{\theta\theta}=\frac{\kappa}{D}N,\qquad
 \alpha_{u\theta}=-h'\frac{\tau}{\kappa} \alpha_{\theta\theta}.
\end{equation*}
The unit normal $N_2=z'Y_v-h'e_4$ is perpendicular to $N$. Since
$Y_{vv}$ is a multiple of $N$, we have
\begin{equation*}
 \ip{\alpha_{uu}}{N_2}=z'h''-h'z''=-\frac1\delta .
\end{equation*}
This component is the negative of the signed curvature of the unit
speed plane curve $(h,z)$. Since $\alpha_{\theta\theta}$ lies along
$N$, the two diagonal entries are independent even where $z'=0$.
Taking the inner product
of~\eqref{eq:annular-annihilator} with $N_2$ gives $S^{uu}=0$.
As $S^{u\theta}=1$, we obtain $\det S=-1$.
\end{proof}

\section{Changing the winding on a warped annulus}\label{sec:warped-annulus}

The two circular ends belong to different members of the
family~\eqref{eq:bent-ribbon}. Before we prescribe the metric
$\rho^2\,\dd u^2+w^2\,\dd\theta^2$, we will need to join these ends
by an isometric immersion of a flat annulus. Adding a collar at
each end then fixes the interval on which the smooth functions
$\rho$ and $w$ must be close to $1$. The freedom to prescribe $\rho$ accounts
for the radial contribution of the remaining circles in
Section~\ref{sec:hyperbolic-space}.

The two end circles are given by
\begin{equation*}
 \zeta_1(\theta)=e^{i\theta},\qquad
 \zeta_3(\theta)=-\tfrac13 e^{-3i\theta}.
\end{equation*}
We regard the complex plane as the first two coordinates of $\R^4$.
Write $b_1=e_3$ and $b_3=-e_3$ for the constant binormals of these
curves. Since their torsion vanishes, the first and last members of
the family~\eqref{eq:bent-ribbon} are
\begin{equation}\label{eq:flat-circular-ends}
 \zeta_m(\theta)+h(u)b_m+z(u)e_4,\qquad m=1,3,
\end{equation}
respectively.

\subsection{The flat annulus}

Allowing $\lambda$ to vary with $u$ in $J_\lambda$ would introduce
an extra term $\lambda'(u)\partial_\lambda J_\lambda$ in the radial
velocity. We interpolate between two ribbons over one common period
$\ell$. By taking the two values of $\lambda$ sufficiently close,
we make the metric error small on this fixed interval. We correct
the metric on a smaller interval, leaving the collars unchanged.
By periodicity, consecutive pieces then agree with the same ribbon
near their join. We retain both non-degeneracy conditions of
Lemma~\ref{lem:relative-annulus} for the second correction.

\begin{lemma}\label{lem:flat-change}
For some positive integer $M$ there exists a smooth equivariant
isometric immersion
\begin{equation*}
 J_*\colon \bigl([0,M\ell]\times\Sph^1,\dd u^2+\dd\theta^2\bigr)\to\R^4
\end{equation*}
satisfying both non-degeneracy conditions of
Lemma~\ref{lem:relative-annulus}. Near $0$ and $M\ell$ it agrees
with~\eqref{eq:flat-circular-ends} for $m=1$ and $m=3$, respectively.
\end{lemma}

\begin{proof}
On $[0,\ell]$ choose a smooth function $\chi$ that is zero near $0$
and one near $\ell$. Fix $0<u_-<u_+<\ell$ so that $\chi$ is
zero near $[0,u_-]$ and one near $[u_+,\ell]$. For
$\lambda_-,\lambda_+$ near a given $\lambda$ put
\begin{equation*}
 J=(1-\chi)J_{\lambda_-}+\chi J_{\lambda_+},\qquad
 D=\dd u^2+\dd\theta^2-G_J .
\end{equation*}
Since $\chi$ is either $0$ or $1$ near each endpoint of $[u_-,u_+]$,
the interpolation agrees there with one of the two flat ribbons, so
$D$ vanishes near both endpoints. Moreover, $(J,D)$ tends to $(J_\lambda,0)$ in
$C^\infty$ as $\lambda_-,\lambda_+$ tend to $\lambda$. By
Lemma~\ref{lem:flat-references} we may therefore apply
Lemma~\ref{lem:relative-annulus} on $[u_-,u_+]\times\Sph^1$.
Since the correcting field vanishes to all orders at both boundary
circles, we can extend it smoothly by zero. The corrected immersion
has the flat metric, agrees with the prescribed maps on the two collars
and satisfies both non-degeneracy conditions throughout $[0,\ell]$.

For each $\lambda$ this construction works for any two parameters
in an open neighborhood of $\lambda$. By compactness we may choose
a subdivision
\begin{equation*}
 0=\lambda_0<\lambda_1<\cdots<\lambda_M=\pi/2
\end{equation*}
such that each consecutive pair belongs to one of these neighborhoods.
On $[j\ell,(j+1)\ell]$ use the translate of the immersion joining
$J_{\lambda_j}$ to $J_{\lambda_{j+1}}$. Near each common boundary
circle, the two adjacent immersions are restrictions of the same
periodic map. Hence they give the required smooth immersion $J_*$.
\end{proof}

\begin{remark}\label{rem:gromov-cylinder}
Gromov~\cite[Section~3.12, p.~59 of the 2015 manuscript]{GromovSurvey}
considers the following problem for $q\in\{4,5\}$. Given smooth
unit speed curves $\gamma_0,\gamma_1\colon\R/L\Z\to\R^q$ with
nowhere vanishing curvature, determine whether there exist $T>0$
and a smooth isometric immersion
\begin{equation*}
 F\colon\bigl([0,T]\times(\R/L\Z),\dd u^2+\dd s^2\bigr)\to\R^q,
 \qquad F(0,s)=\gamma_0(s),\quad F(T,s)=\gamma_1(s).
\end{equation*}
Lemma~\ref{lem:flat-change} treats the case $q=4$, $L=2\pi$,
$\gamma_0=\zeta_1+\delta e_3$ and $\gamma_1=\zeta_3-\delta e_3$.
\end{remark}

\subsection{Prescribing the metric}

We now keep the interval of $J_*$ fixed and take $(\rho,w)$ close
to $(1,1)$. A correction flat at the boundary leaves all boundary
derivatives unchanged. We must therefore realize the prescribed
metric at both ends before applying Lemma~\ref{lem:relative-annulus}
again.

\begin{proposition}\label{prop:frequency-change}
There exist $U>0$ and a neighborhood of $(1,1)$ in
$C^\infty([0,U])^2$ with the following property. For each $(\rho,w)$ in this
neighborhood there is a smooth isometric immersion
\begin{equation*}
 G\colon\bigl([0,U]\times\Sph^1,\rho(u)^2\,\dd u^2+w(u)^2\,\dd\theta^2\bigr)\to\R^4
\end{equation*}
that near $0$ and $U$ is given, respectively, by
\begin{equation}\label{eq:warped-circular-collars}
 \bigl(w(u)\zeta_m(\theta),k_m,Z_m(u)\bigr),\qquad
 Z_m'=\sqrt{\rho^2-(w'/m)^2},\qquad m=1,3,
\end{equation}
where $k_1,k_3$ are constants.
\end{proposition}

\begin{proof}
Put $T=M\ell$ as in Lemma~\ref{lem:flat-change}, fix $\eta>0$
and set $U=T+2\eta$. On $[-\eta,T+\eta]$ we write $\rho(u),w(u)$
for $\rho(u+\eta),w(u+\eta)$, respectively. We take $(\rho,w)$
close enough to $(1,1)$
that $w>0$ and $|w'|<\rho$.

Write $u_1=0$ and $u_3=T$. On each circular end let $H_m,Z_m$ be
the components along $b_m,e_4$, respectively. The radius $w/m$
contributes $(w'/m)^2$ to the radial coefficient. Thus the metric
fixes the length of $(H_m',Z_m')$ and leaves its direction free.
We retain the direction $h'b_m+z'e_4$ on the inside collar and
choose $e_4$ near the outer endpoint to obtain a surface of revolution.

On each of the two added intervals and a small adjacent collar
inside $[0,T]$ choose a smooth function $\varphi_m$ equal to
$(u-u_m)/\delta$ on the inside collar and near $u_m$, and zero
near the outer endpoint. Define $H_m,Z_m$ by
\begin{align*}
 (H_m',Z_m')&=\sqrt{\rho^2-(w'/m)^2}
                       \,(-\sin\varphi_m,\cos\varphi_m),\\
 (H_m,Z_m)(u_m)&=(\delta,0).
\end{align*}
The maps
\begin{equation*}
 G_m(u,\theta)=w(u)\zeta_m(\theta)+H_m(u)b_m+Z_m(u)e_4
\end{equation*}
are equivariant. Since $|\zeta_m|=1/m$, $|\zeta_m'|=1$ and
$\ip{\zeta_m}{\zeta_m'}=0$, we have
\begin{equation*}
 G_m^*g_{\R}=\bigl((w'/m)^2+(H_m')^2+(Z_m')^2\bigr)\,\dd u^2+w^2\,\dd\theta^2
       =\rho^2\,\dd u^2+w^2\,\dd\theta^2 .
\end{equation*}
When $\rho=w=1$, the pair $(H_m,Z_m)$ coincides with $(h,z)$ on the
inside collar since $u_m$ is a multiple of $\ell$. Thus $G_m$
agrees there with $J_*$ by~\eqref{eq:flat-circular-ends}.

On $[0,T]$ take smooth cutoffs $\chi_m$ equal to one near $u_m$,
with disjoint supports in the inside collars. Set
\begin{equation*}
 J=J_*+\sum_{m=1,3}\chi_m(G_m-J_*),\qquad
 D=\rho^2\,\dd u^2+w^2\,\dd\theta^2-G_J .
\end{equation*}
Then $D$ vanishes near both ends of $[0,T]$. The formulas for
$G_m$ show that $(J,D)\to(J_*,0)$ in $C^\infty$ as $(\rho,w)\to(1,1)$.
We may therefore apply Lemma~\ref{lem:relative-annulus} on all of
$[0,T]\times\Sph^1$. At $u_m$ the corrected immersion agrees with
$G_m$ to all orders. We therefore extend it smoothly by $G_m$ on
the corresponding added interval.

Since $\varphi_m=0$ near either outer endpoint, $H_m$ is constant
there and $Z_m'$ has the value in~\eqref{eq:warped-circular-collars}.
The constant $k_m$ is the $e_3$ component of $H_m b_m$ there.
Translating back to $[0,U]$ gives the proposition.
\end{proof}

\section{Proof of Theorem B}\label{sec:hyperbolic-space}

By changing the winding of one circle at a time we can keep the
other $n-2$ circles in mutually orthogonal planes. This leaves
precisely four coordinates in $\R^{2n}$ for the annulus of
Proposition~\ref{prop:frequency-change}.

Fix $n\ge2$ and put $r=n-1$. In the upper half-space model write $t=-\log s$,
where $s>0$ is the Euclidean height. The metric of $\HH^n$ on
$\R\times\R^r$ becomes
\begin{equation}\label{eq:horospherical-metric}
 g_{\HH}=\dd t^2+e^{2t}\sum_{j=1}^r \dd x_j^2 .
\end{equation}
We identify $\R^{2n}$ with $\C^r\oplus\R^2$. For $b>0$ the circle
$b e^t e^{ix_j/b}$ contributes
\begin{equation}\label{eq:circle-metric}
 |\dd(b e^t e^{ix_j/b})|^2=b^2e^{2t}\,\dd t^2+e^{2t}\,\dd x_j^2 .
\end{equation}
Thus each circle accounts for one horizontal coefficient and part
of the radial coefficient.

To repeat the strip, we will need to match its two collars. The factor $e^t$
enlarges all the radii across the strip and the change of winding
divides one of them by three. We choose the width of the strip
and the initial radii so as to recover the same radii in cyclic
order at the upper end. A hyperbolic isometry and a rigid motion
of the ambient space then identify the two collars.

\begin{theoremB}
\hyperbolictheorem
\end{theoremB}

\begin{proof}
Let $a_1,\ldots,a_r$ be the initial radii and $L$ the width of
the strip. Writing $d=e^L$, we see that the product of the radii
changes by the factor $d^r/3$. A cyclic permutation preserves this
product, so $d^r=3$. For the circles whose winding stays fixed we
need $da_j=a_{j-1}$ for $2\leq j\leq r$. Thus, for $a>0$ to be
chosen sufficiently small, we put
\begin{equation*}
 d=3^{1/r},\qquad L=\log d,\qquad
 a_j=a d^{1-j}\quad (1\leq j\leq r),\qquad
 A^2=\sum_{j=2}^r a_j^2 .
\end{equation*}
For $n=2$ we have $A=0$ and $L=\log 3$, the difference between
the two critical heights of the surfaces of revolution. The choice
of radii gives
\begin{equation}\label{eq:cyclic-radii}
 d(a_1/3,a_2,\ldots,a_r)=(a_r,a_1,\ldots,a_{r-1}).
\end{equation}

We keep the circles corresponding to $x_2,\ldots,x_r$ in fixed
orthogonal planes. By~\eqref{eq:circle-metric} they already contribute
$A^2e^{2t}$ to the radial coefficient. Thus the metric to be
realized in the remaining four coordinates is
\begin{equation*}
 g_{*}=(1-A^2e^{2t})\,\dd t^2+e^{2t}\,\dd x_1^2 .
\end{equation*}
Put $t_*=L/2$ and $\epsilon=ae^{t_*}$. The same change of variables
$t=t_*+\epsilon u$, $x_1=a\theta$ as in the case $n=2$ gives
\begin{equation*}
 g_{*}=\epsilon^2\bigl(\rho^2\,\dd u^2+w^2\,\dd\theta^2\bigr),\qquad
 w=e^{\epsilon u},\qquad \rho=\sqrt{1-A^2e^{2t_*}w^2}.
\end{equation*}
This is why we needed the freedom to prescribe $\rho$ as well as
$w$ in Proposition~\ref{prop:frequency-change}. Since the interval
$[0,U]$ in that proposition is fixed and $A$ is a constant multiple
of $a$, the pair $(\rho,w)$ tends to $(1,1)$ in $C^\infty([0,U])^2$
as $a\to0$. At the same time the width $\epsilon U$ of the transition
in $t$ tends to zero. Choose $a>0$ small enough for the proposition
to apply, with $t_*+\epsilon U<L$ and $(A^2+a^2)e^{2L}<1$.

For the resulting immersion $G$ put
\begin{equation*}
 V(t,x_1)=\epsilon G\bigl((t-t_*)/\epsilon,x_1/a\bigr).
\end{equation*}
Thus $G_V=g_{*}$ on $[t_*,t_*+\epsilon U]\times\R$ and $V$ has period
$2\pi a$ in $x_1$. Since $w'=\epsilon w=ae^t$,
\eqref{eq:warped-circular-collars} gives on the two collars
\begin{equation}\label{eq:rescaled-collars}
 \begin{aligned}
 V(t,x_1)&=\bigl(ae^t\zeta_m(x_1/a),c_m,Y_m(t)\bigr),\\
 Y_m'(t)&=\sqrt{1-(A^2+a^2/m^2)e^{2t}},\qquad m=1,3,
 \end{aligned}
\end{equation}
where $c_m=\epsilon k_m$ and $Y_m(t)=\epsilon Z_m(u)$.
These formulas extend $V$ to a neighborhood of $[0,L]\times\R$
with the same metric and period.

Write $V=(V_{\C},V_{\R^2})$ according to the splitting
$\R^4=\C\oplus\R^2$. For $x=(x_1,\ldots,x_r)$ put
\begin{equation*}
 F_0(t,x)=\bigl(V_{\C}(t,x_1),
          (a_j e^t e^{ix_j/a_j})_{j=2}^r,V_{\R^2}(t,x_1)\bigr).
\end{equation*}
Since the summands take values in mutually orthogonal subspaces,
\eqref{eq:circle-metric} gives
\begin{equation*}
 G_{F_0}=g_{*}+A^2e^{2t}\,\dd t^2+e^{2t}\sum_{j=2}^r \dd x_j^2=g_{\HH} .
\end{equation*}

Although the radii agree in cyclic order, we must also match the
angular parametrizations and the last two coordinates on an open
collar to repeat the immersion smoothly. Consider the hyperbolic isometry
\begin{equation*}
 D(t,x)=\bigl(t+L,d^{-1}(x_r,x_1,\ldots,x_{r-1})\bigr).
\end{equation*}
We claim that there exists a Euclidean motion $P$ such that
\begin{equation}\label{eq:collar-matching}
 F_0(Dp)=P F_0(p)
\end{equation}
on a neighborhood of $\{0\}\times\R^r$, where $p=(t,x)$. In fact, let
$(\xi_1,\ldots,\xi_r)$ be the complex components of $F_0(p)$ there.
By~\eqref{eq:cyclic-radii} those of $F_0(Dp)$ are
\begin{equation*}
 (-\overline{\xi_r},\xi_1,\ldots,\xi_{r-1}).
\end{equation*}
The first component follows from
$ae^{t+L}\zeta_3(x_r/(da))=-a_r e^t e^{-ix_r/a_r}$.
For the real components, taking squared norms in~\eqref{eq:cyclic-radii}
gives
\begin{equation*}
 d^2(A^2+a^2/9)=A^2+a^2 .
\end{equation*}
It follows from~\eqref{eq:rescaled-collars} that
$Y_3'(t+L)=Y_1'(t)$. Thus $v_0=(c_3-c_1,Y_3(t+L)-Y_1(t))$ is
constant on this collar, and we can take
\begin{equation*}
 P(\xi_1,\ldots,\xi_r,v)
    =(-\overline{\xi_r},\xi_1,\ldots,\xi_{r-1},v+v_0)
\end{equation*}
(for $r=1$ the complex part of $P$ is simply
$\xi_1\mapsto-\overline{\xi_1}$).

Choose $0<2\eta<L$ so that $F_0$ is defined on
$(-\eta,L+\eta)\times\R^r$ and~\eqref{eq:collar-matching} holds
for $|t|<\eta$. For $p$ in this initial strip define
\begin{equation}\label{eq:global-extension}
 F(D^kp)=P^k F_0(p),\qquad k\in\Z .
\end{equation}
Only consecutive translates overlap and the definitions coincide
there. These translates cover $\R\times\R^r$ locally finitely.
Consequently $F$ is smooth and induces the complete
metric~\eqref{eq:horospherical-metric} on all of $\HH^n$.

Finally $F_0$ has period $2\pi a_j$ in each variable $x_j$.
For every $i\geq0$ the norm $|\nabla^i\alpha_{F_0}|$ is therefore
bounded on $[0,L]\times\R^r$ by compactness of the quotient
by these periods. Equation~\eqref{eq:global-extension} transports
this bound to every translate, which proves the assertion.
\end{proof}

\section*{AI Disclosure}\label{sec:ai-disclosure}

The author used OpenAI's GPT-6 Astra and, more recently, GPT-6.2 Astra
in the mathematical development of this work. The starting point was
the author's study of the constructions of Mirandola and
Vit\'orio~\cite{MirandolaVitorio15}. An earlier approach led to
smooth isometric immersions of $\HH^n$ into $\R^{2n+1}$ and embeddings
for $n=2,3$. To separate points, the author combined oscillations with
a choice of parameters based on Sard's theorem, in the spirit of
Whitney's embedding theorem.

To investigate whether the ambient dimension could be reduced by one,
the author used Astra to study the work of OpenAI~\cite{OpenAI},
adapt its oscillatory construction and finite expansion, and develop
the differential right inverse in Section~\ref{sec:inverse}. After
several attempts at real analytic approximation, Astra suggested the
variable smoothing scale and the moment conditions on the Gaussian
kernel that preserve the estimates needed for Newton's method
(Section~\ref{sec:correction}).

With the help of GPT-6.3 Astra, the author simplified both proofs by
choosing a planar initial embedding in Part~I and allowing both metric
coefficients on the annulus to vary in Part~II. The model also assisted with the
writing, organization and style of the manuscript. The author used
GPT-6.2 Astra to autoformalize
Theorems~\ref{thm:plane-embedding} and~\ref{thm:hyperbolic-immersion}
in Lean~4. The source files for the formalization are hosted at
\url{https://github.com/FelippeGuima/hyperbolic-isometric-immersions}.
The author takes full responsibility for the mathematical
content and the final text.

\section*{Acknowledgments}
The author was partially supported by the Brazilian National Council for
Scientific and Technological Development (CNPq), grants 409513/2023-7 and
406078/2025-4.

\printbibliography
\end{document}